%% file: template_v3.tex
\documentclass[11pt,reqno]{amsart}

\usepackage{amsmath,amssymb,mathtools}
\usepackage{mathrsfs}

\usepackage{graphicx}
\graphicspath{{numerics/two_squares_experiment/}{numerics/convergence_experiment/}}

\usepackage[font=small,labelfont=bf,hypcap=false]{caption}
\usepackage{float}
\usepackage{booktabs}
\usepackage{tikz}
\usetikzlibrary{angles,quotes,calc,arrows.meta,positioning}
\definecolor{cT}{RGB}{31,119,180}
\definecolor{cTp}{RGB}{214,96,0}
\definecolor{cSeg}{RGB}{60,60,60}
\definecolor{cQ}{RGB}{200,30,60}

\usepackage[mathlines]{lineno}
\usepackage[margin=1in]{geometry}

\usepackage{hyperref}
\usepackage{cleveref}

\newtheorem{theorem}{Theorem}[section]
\newtheorem{lemma}[theorem]{Lemma}
\newtheorem{proposition}[theorem]{Proposition}
\newtheorem{corollary}[theorem]{Corollary}
\theoremstyle{definition}
\newtheorem{definition}[theorem]{Definition}

\theoremstyle{remark}
\newtheorem{remark}[theorem]{Remark}
\numberwithin{equation}{section}

\newcommand{\Th}{\mathcal T_h}        
\newcommand{\Fh}{\mathcal F_h}        
\newcommand{\Fi}{\mathcal F_h^{i}}    
\newcommand{\Fb}{\mathcal F_h^{b}}    
\newcommand{\VDG}{V^1_{DG}}
\newcommand{\CRm}{CR(m)}
\newcommand{\CRz}{CR_0(m)}
\newcommand{\CRq}{CR(q)}
\newcommand{\Zsp}{\mathcal Z}
\newcommand{\jump}[1]{[#1]}
\newcommand{\avg}[1]{\{#1\}}
\newcommand{\A}{\mathsf A}
\newcommand{\M}{\mathsf J} 
\newcommand{\Smat}{\mathsf S}
\newcommand{\D}{\mathsf D}
\newcommand{\mfm}{\mathfrak m}
\newcommand{\mfM}{\mathfrak M}       
\newcommand{\mfMt}{\widetilde{\mathfrak M}}  
\newcommand{\dfield}{\mathsf d_h}        

\makeatletter
\let\originalsetauthors\@setauthors
\renewcommand{\@setauthors}{%
  \originalsetauthors
  \begin{center}
  \vspace{0.2em}
  \small Schwarzman College of Computing, Massachusetts Institute of Technology,
  \\
  \small Department of Mathematics, University of Wisconsin–Madison, Madison,
  \\  
  \href{mfabien@mit.edu}{mfabien@wisc.edu},
  \href{mfabien@mit.edu}{mfabien@mit.edu}
  \end{center}
}
\makeatother
\begin{document}
 
\title{Bound-preserving weakly penalized discontinuous Galerkin method
for elliptic problems
}

\author{Maurice S. Fabien}
\address{Schwarzman College of Computing, Massachusetts Institute of Technology,77 Vassar St Cambridge, MA 02139
\\
University of Wisconsin-Madison, Department of Mathematics, 500 Lincoln Drive, Madison, WI 53706
}
\email{mfabien@mit.edu}

\maketitle

\begin{abstract}
We develop a linear, locally conservative discontinuous Galerkin method
for elliptic diffusion--reaction problems on triangular meshes.
The method is equivalent to a Petrov--Galerkin Crouzeix--Raviart
formulation with geometrically shifted continuity points.
This equivalence yields a penalty-free reduced system with one
unknown per interior edge and a DG solution independent of the
positive penalty parameters.

Under Delaunay-like mesh assumptions the reduced matrix is a nonsingular M-matrix
with consistent mass. This yields bounds on selected pointwise values and cell averages, enabling conservative
bound-preserving limiting.

We prove first-order energy-norm convergence under suitable mesh
and regularity assumptions, and second-order $L^2$ convergence
under stronger regularity and an additional condition on the mesh. Numerical experiments demonstrate the discrete bounds
and illustrate the role of this condition in achieving
second-order $L^2$ accuracy.
\end{abstract}


\maketitle

\section{Introduction}

	Elliptic and reaction–diffusion equations often describe quantities subject to physical bounds, such as nonnegative concentrations or fractions constrained to lie between zero and one. Numerical approximations should respect these bounds while preserving the local balance between diffusive fluxes, sources, and reactions. Stability and convergence alone do not guarantee these properties: a computed solution may exhibit undershoots or overshoots, and correcting such violations can alter the balance within individual cells. This motivates the development of discretizations that combine bound preservation and local conservation with provable accuracy and an efficient solution procedure.

 
For linear finite element discretizations of elliptic equations,
discrete maximum principles can be obtained from monotonicity of
the algebraic system under suitable mesh
conditions~\cite{CiarletRaviart1973}. For reaction--diffusion
problems with a consistent reaction term, sufficient conditions
relate the element angles and mesh size to the diffusion and
reaction coefficients~\cite{BrandtsKorotovKrizek2008}.
For anisotropic diffusion, Delaunay-type criteria provide less
restrictive alternatives to elementwise nonobtuse-angle
conditions~\cite{Huang2011}. Linear monotone constructions also
include edge-averaged finite element
schemes~\cite{XuZikatanov1999} and upwind nonconforming
methods~\cite{OhmoriUshijima1984}. Conservation and monotonicity
have also been combined in a mixed-hybrid discontinuous
Petrov--Galerkin formulation that reduces to a nonconforming
system, with a discrete maximum principle and first-order
discrete $H^1$ accuracy established on nonobtuse
meshes~\cite{CausinSaccoBottasso2005}. Related results for
lowest-order weak Galerkin methods establish bounds for both
edge and element unknowns under mesh conditions adapted to the
diffusion tensor~\cite{HuangWang2015}.

For steady elliptic problems, combining linearity, high-order
accuracy, bound preservation, and local conservation within the
discontinuous Galerkin (DG) framework remains challenging. Standard
high-order DG discretizations do not generally produce monotone
system matrices. For piecewise linear interior penalty DG methods
in one dimension, sufficient conditions for a discrete maximum
principle are established in~\cite{horvath2013discrete}, with
restrictions involving the mesh size and penalty parameter.
In two dimensions, an M-matrix structure is established a incomplete
interior penalty (IPDG) discretization on uniform Cartesian meshes, using under-integration and a suitable penalty
parameter~\cite{liu2023positivitypreservingimplicitexplicitschemehigh}.

A related approach uses reconstructed piecewise affine spaces
within an IPDG formulation to obtain a cell-centered Galerkin
method with one unknown per cell~\cite{fabien2026cell}.
For a model Poisson problem, in any dimension on structured Carestian meshes, the resulting
matrix is shown to be inverse-positive, without necessarily
being an M-matrix. Positivity preservation is also established
for certain linear, low-order hybrid discontinuous Galerkin
discretizations of stationary diffusion problems~\cite{KnoblochHDG}.  
	
Nonlinear approaches enforce bounds through solution-dependent
stabilization or constraints on the discrete solution.
Examples include nonlinear shock capturing and algebraic flux
correction~\cite{BurmanErn2005,KuzminShashkovSvyatskiy2009,fabien2025bound,fabien2027entropy},
as well as nodal projection methods that avoid angle
restrictions~\cite{BarrenecheaGeorgoulisPryerVeeser2024,BarrenecheaLedererRupp2026}.
These approaches introduce nonlinear discrete problems even
when the underlying differential equation is linear.

	 Nonlinear graph-based diffusion provides discrete maximum principles on general meshes were examined in~\cite{BadiaBonillaHierro2017}, while composite formulations enforce prescribed bounds at selected points within polytopic elements~\cite{AmiriBarrenecheaGeorgoulisPryer2025}. Local conservation can be incorporated explicitly through constrained mixed formulations, in which bound inequalities and elementwise balance equations are imposed within a convex quadratic program~\cite{MudunuruNakshatrala2016}.	
	
 For a more comprehensive review of the literature, we refer the reader to~\cite{barrenechea2024finite,BarrenecheaJohnKnobloch2025}.
  

Weakly penalized DG methods provide a connection between discontinuous
and nonconforming finite element approximations
\cite{Burman2009,AyusoZikatanov2009}. For piecewise linear
approximations, the discontinuous space admits a direct-sum
decomposition into the Crouzeix--Raviart (CR) space and a complementary
space associated with jumps of the face averages. For these interior
penalty formulations, restricting the diffusion bilinear form to the
CR space recovers the standard nonconforming bilinear form. This
structure provides a basis for both the analysis of DG methods and
the construction of efficient solvers. Our objective is to exploit
this connection to construct a high-order accurate, linear, locally conservative DG
method with provable bounds on selected pointwise values and cell
averages under explicit mesh conditions.
   
	We demonstrate that the resulting scheme admits discrete bound estimates on Delaunay-like meshes and achieves first-order accuracy in the energy norm under suitable regularity assumptions. Second-order accuracy in the \(L^2\) norm holds under stronger regularity and additional mesh conditions.

Under the hypotheses of the corresponding bound theorems, the bounds hold for certain pointwise values and for the cell averages of the computed solution. These bounded cell averages make conservative bound-preserving postprocessing possible. If bounds are required throughout every cell, standard conservative limiters can enforce the same bounds while preserving every cell integral, and hence the total mass. The bound estimates are established with the consistent mass matrix, without requiring mass lumping.

The starting point is a weakly penalized discontinuous Galerkin scheme \cite{Burman2009,AyusoZikatanov2009}. We modify this scheme by exploiting the connection between the discontinuous piecewise linear space and the Crouzeix–Raviart (CR) finite element space.

A key result is that the modified DG scheme is equivalent to a Petrov–Galerkin method on a Crouzeix–Raviart-type space (PGCR). This equivalence allows us to establish the properties of the DG scheme through the reduced PGCR formulation.
 
	In the PGCR formulation, neighboring affine pieces are required to agree at points selected by a local geometric rule. These points are shifted from the usual edge midpoints as needed to ensure the desired discrete bounds. Their locations are determined entirely by the mesh geometry and fixed before the solve, so the method remains linear. 
 
	The PGCR formulation exposes a nonsingular M-matrix structure under explicit mesh conditions, providing the basis for the bound-preservation analysis. The equivalence allows the DG solution to be computed with approximately half as many unknowns, using one unknown per interior face. The resulting linear system contains no penalty parameter. For pure diffusion, this reduced matrix is additionally symmetric positive definite.

	Numerical experiments compare the proposed method with the classical CR and unmodified weakly penalized DG schemes, demonstrating simultaneous lower and upper bound violations in the latter two methods. Convergence studies also illustrate the distinct roles of the mesh assumptions: first-order energy convergence persists on families where the additional condition for second-order \(L^2\) convergence fails, while the \(L^2\) rate deteriorates.


	The paper is organized as follows. Section~\ref{sec_model} states the model problem and
the bounds its solution satisfies. Section~\ref{sec_prelim} collects the mesh
conditions, the Crouzeix--Raviart space and its complement in the DG space, and the
continuity points $q_F$ at which interelement continuity will be imposed.
Section~\ref{sec_displacement} introduces the displacement field $\dfield$ and the
displacement condition (B) used in the $L^2$ estimate.
Section~\ref{sec_method} states the DG method, shows that it is equivalent to a
Petrov--Galerkin method on a Crouzeix--Raviart-type space, gives its matrix form and its
consistent mass matrix in closed form, and proves local conservation.
Section~\ref{sec_analysis} proves monotonicity on Delaunay-like meshes and shows
that the reduced diffusion matrix is symmetric positive definite.
Section~\ref{sec_bounds} proves the discrete
bounds, two-sided for $\mu > 0$ and one-sided for $\mu = 0$. Section~\ref{sec_accuracy}
compares the PGCR solution with the standard CR solution to prove an energy-norm
estimate of order $h$ and, under the additional condition (B), an $L^2$ estimate
of order $h^2$.
Section~\ref{sec_numerics} reports numerical experiments and
Section~\ref{sec_conclusions} concludes.

\section{Model problem}
\label{sec_model}

Let $\Omega \subset \mathbb R^2$ be a bounded Lipschitz polygon. We consider
\begin{align}
  \mu u - \kappa \Delta u &= f \ \text{ in } \Omega,\label{eq_model} 
  \\ \notag
  u &= g \ \text{ on } \partial\Omega,   
\end{align}
with constants $\mu \ge 0$, $\kappa > 0$, $f \in L^2(\Omega)$, and $g$ continuous on
$\partial\Omega$ and the trace of some $u_g \in H^1(\Omega)$. The weak formulation
of~\eqref{eq_model} has a unique solution $u \in H^1(\Omega)$: the function
$u_0 = u - u_g$ solves $\mu u_0 - \kappa\Delta u_0 = f - \mu u_g + \kappa\Delta u_g$
weakly with homogeneous Dirichlet data and a right-hand side in $H^{-1}(\Omega)$, and
the Lax--Milgram theorem \cite{BrennerScott2008} on $H^1_0(\Omega)$ gives a
unique $u_0$; the bilinear form is coercive on $H^1_0(\Omega)$ for every $\mu \ge 0$,
by the Poincar\'e inequality when $\mu = 0$.

Given $a, b \in \mathbb R$ with $a \le b$, if $\mu a \le f \le \mu b$ a.e.\ in $\Omega$ and
$a \le g \le b$ on $\partial\Omega$, then $a \le u \le b$ a.e.\ in $\Omega$. This is the comparison principle for~\eqref{eq_model}
with the constants $a$ and $b$ as sub- and supersolution: $w = u - b$ satisfies
$\mu w - \kappa\Delta w = f - \mu b \le 0$ weakly in $\Omega$ and $w \le 0$ on
$\partial\Omega$, so $w \le 0$ by the weak maximum principle for weak solutions of
equations with nonnegative zeroth-order coefficient
\cite{GilbargTrudinger2001}; the same argument applied to $a - u$ gives the
lower bound. These are the bounds the discrete solution should respect.

The two ends of the range $\mu \ge 0$ ask for different statements, and we prove both.
For $\mu > 0$ the hypothesis above reads $a \le f/\mu \le b$ and constrains $f$ and $g$
separately; this is the two-sided bound of Theorem~\ref{thm_bounds}. For $\mu = 0$ it
degenerates to $f \equiv 0$, and the right statement is the one-sided maximum principle:
if $f \le 0$ a.e.\ then $u \le \max_{\partial\Omega} g$, and if $f \ge 0$ a.e.\ then
$u \ge \min_{\partial\Omega} g$, by the same comparison with the constant
$\max g$, respectively $\min g$. This is the discrete statement of
Theorem~\ref{thm_bounds_mu0}. Both the mass matrix and the load vector of the scheme
below are taken exactly, so that the discrete problem is a consistent discretization
of~\eqref{eq_model} for every $\mu \ge 0$ and degenerates correctly as $\mu \to 0$.

\input{section_prelims}
\input{section_PGCR}             
\input{section_PGCR_part2}       
\input{section_bound_preserving}
\input{section_analysis}         

\section{Numerical Experiments}
\label{sec_numerics}
Several numerical experiments are conducted in this section. Quadrature rules with nonnegative weights are used to approximate integrals where necessary. The Delaunay mesh generator Triangle~\cite{Shewchuk1996Triangle} is used for the meshes in these experiments. No tuning was done to ensure any meshes satisfy (A) or (B). It was found computationally (results not shown here), that default Delaunay mesh generator options resulted in the PGCR scheme having robust  bound-preservation properties, as well as second order accuracy for sufficiently smooth solutions.


\input{numerics/convergence_experiment/convergence_experiment}

\input{numerics/two_squares_experiment/two_squares_experiment}

\section{Conclusions}
\label{sec_conclusions}
This paper presented a discontinuous Galerkin method for elliptic problems that is high-order accurate, bound-preserving for certain quantities, and is valid on unstructured meshes. The key mechanism leverages the connection between the Crouzeix--Raviart space, and the traditional piecewise linear DG space. The underlying DG scheme is demonstrated to be equivalent to a Petrov--Galerkin Crouzeix--Raviart formulation with geometrically shifted  continuity points. Due to this equivalency, we are able to analyze the PGCR scheme directly, and show it has certain monotone and M-matrix structures, with some mild Delaunay-like mesh conditions. Another results of this equivalency is that the DG scheme is actually parameter free, and retains local and global mass conservation.   Convergence for sufficiently smooth solutions and source terms is established: first-order energy-norm convergence and second-order $L^2$ convergence. Future work includes extending this technique to convection-diffusion problems, and three-dimensional modifications. The construction relies heavily on the nature of Delaunay triangulations in 2D and the bound-preserving properties of Crouzeix--Raviart. In 3D, the Crouzeix--Raviart method has even more stringent conditions on the mesh to ensure bound-preservation.


\section{Acknowledgements}
The author gratefully acknowledges the startup funds provided by MIT Schwarzman College of Computing.

\appendix
\input{section_appendix}

\bibliographystyle{plain}
\bibliography{references}

\end{document}

%% file: section_prelims.tex
\section{Preliminaries}
\label{sec_prelim}
Before the method is stated in Section~\ref{sec_method}, two ingredients are needed. The first is the mesh condition (A) of Delaunay type
(Section~\ref{sec_mesh}). The angles opposite each face decide the signs of the
stiffness matrix, and the monotonicity theory is a statement about those angles. The
second is the Crouzeix--Raviart space, its complement in the DG space
(Section~\ref{sec_spaces}), and the points $q_F$ off the faces at which continuity
will be imposed (Section~\ref{sec_offsets}); the method will be shown to reduce exactly
to a Petrov--Galerkin method on the resulting space. Where $q_F$ may be placed is a
question about the mesh, which is why the two are presented together.

\subsection{Mesh and notation}
\label{sec_mesh}

Let $\Th$ be a quasi-uniform, shape-regular, contact-regular, conforming triangulation of $\Omega$ into cells $T$, with faces
(edges) $\Fh = \Fi \cup \Fb$ split into interior and boundary faces. For a cell $T$
and a face $F \subset \partial T$ we write $|T|$, $|F|$ for area and length, $m_F$ for
the midpoint of $F$, $n^T_F$ for the unit normal to $F$ outward from $T$, and
$\phi^T_F$ for the angle of $T$ opposite $F$. An interior face
$F = \partial T^+ \cap \partial T^-$ carries a fixed unit normal $n$ pointing from $T^+$
to $T^-$; a boundary face carries the outward normal. For a function $v$ that is smooth
on each cell, the jump and average on an interior face are
\[
  \jump{v} = v^+ - v^-, \qquad \avg{v} = \tfrac12 (v^+ + v^-),
\]
with $v^\pm = v|_{T^\pm}$; on a boundary face $\jump{v} = v$ and $\avg{v} = v$.
We write $\Pi^0_F : L^2(F) \to \mathcal P^0(F)$ for the $L^2$-orthogonal projection
onto constants on $F$. For piecewise $H^1$ functions we write
$|v|_h^2 := \sum_{T\in\Th}\|\nabla v\|_{L^2(T)}^2$ for the squared broken $H^1$ seminorm.

By shape regularity, all cell angles are bounded below by $\theta_0>0$
independently of $h$. We impose the following geometric condition.
\begin{itemize}
  
\item[(A)] Every interior face satisfies $\phi^T_F+\phi^{T'}_F\le\pi$ (the Delaunay condition), with strict inequality whenever one of the two angles is obtuse, and no vertex other than its endpoints lies strictly inside the circle having a boundary face as diameter (its diametral circle \cite{Shewchuk2002}). The second condition implies that the angle opposite a boundary face is at most $\pi/2$; for convex $\Omega$ the two are equivalent.  
\end{itemize}

\subsection{Discrete spaces}
\label{sec_spaces}
  Define $\mathcal{P}_1(T)$ to be the space of polynomials of degree less than or equal to one on a cell $T\in \Th$.  Let $\VDG$ be the space of piecewise linear functions on $\Th$, without continuity
requirements,
\[
\VDG =  \{ v \in L^2(\Th) : v|_T\in \mathcal{P}_1(T) \ \ \forall T \in \Th \},
\]
 and let
\[
  \CRm = \{ v \in \VDG : \jump{v}(m_F) = 0 \ \ \forall F \in \Fi \}, \qquad
  \CRz = \{ v \in \CRm : v(m_F) = 0 \ \ \forall F \in \Fb \}
\]
be the Crouzeix--Raviart space and its subspace with homogeneous boundary values
\cite{CrouzeixRaviart1973}. For each face $F$ the global CR basis function $\varphi_F$
is the element of $\CRm$ with $\varphi_F(m_G) = \delta_{FG}$.  On a cell $T$ with
$F \subset \partial T$, $\varphi_F|_T = 1 - 2\lambda$ with $\lambda$ the barycentric
coordinate of the vertex opposite $F$; we use repeatedly that
\begin{equation}
  \varphi_F \equiv 1 \text{ on } F, \qquad
  \varphi_F \text{ has zero mean on each other face of } T, \qquad
  \nabla\varphi_F|_T = \tfrac{|F|}{|T|}\, n^T_F .
  \label{eq_CRbasis}
\end{equation}
The CR element stiffness, acting on midpoint values, is
\begin{equation}
  (\Smat_T)_{FG} = \int_T \nabla\varphi_F \cdot \nabla\varphi_G
  = \frac{|F|\,|G|\; n^T_F \cdot n^T_G}{|T|}, \qquad F, G \subset \partial T .
  \label{eq_S_T}
\end{equation}

It is known that $\VDG = \CRm \oplus \Zsp$, where
\[
  \Zsp = \{ z \in \VDG : \avg{z}(m_F) = 0 \ \ \forall F \in \Fi, \quad
                          z(m_F) = 0 \ \ \forall F \in \Fb \},
\]
see \cite{Burman2009,AyusoZikatanov2009}. For the weakly penalized DG diffusion forms, testing against $z\in Z$ decouples from the homogeneous CR component of the trial function (see \cite{AyusoZikatanov2009}). 

 A basis of $\Zsp$ is given by
$z_F = \varphi_F$ on $T^+$, $z_F = -\varphi_F$ on $T^-$, $z_F = 0$ elsewhere, one for
each $F \in \Fi$. By~\eqref{eq_CRbasis}, $\Pi^0_{G}\jump{z_F} = 2\delta_{FG}$ and
$\avg{z_F}(m_G) = 0$ for every face $G$. The projection of $\VDG$ onto $\CRz$ along
$\Zsp$ (and along the boundary basis functions) is
\begin{equation}
  \Pi v = \sum_{F \in \Fi} \avg{v}(m_F)\, \varphi_F ,
  \qquad \Pi \varphi_G = \varphi_G \ (G \in \Fi), \quad \Pi z_F = 0, \quad
  \Pi \varphi_F = 0 \ (F \in \Fb).
  \label{eq_Pi}
\end{equation}
The observation that a $P_1$ DG method with midpoint penalty collapses to the CR
element goes back to \cite{Hansbo2003}.

\subsection{Continuity points}
\label{sec_offsets}

\begin{definition}[Continuity points]
\label{def_q}
For an interior face $F = \partial T^+ \cap \partial T^-$ with normal $n$ from $T^+$
to $T^-$, the continuity point of $F$ is
\[
  q_F = m_F + \nu_F\, |F|\, n , \qquad \nu_F \in \mathbb R ,
\]
a point on the perpendicular bisector of $F$. On boundary faces $q_F = m_F$.
We call the numbers $\nu_F$ the \emph{offsets}; offsets
   satisfying~\eqref{eq_admissible} below on every interior face are called
   \emph{admissible}.
\end{definition}

For a cell $T$ and a face $F \subset \partial T$ we also use the cell-local form
\[
  q_F = m_F - s^T_F\, |F|\, n^T_F ,
\]
in which $s^T_F > 0$ means that $q_F$ lies on the $T$ side of $F$. Since
$n^{T^-}_F = -n = -n^{T^+}_F$ on an interior face, $s^{T^-}_F = \nu_F = -s^{T^+}_F$;
on boundary faces $s^T_F = 0$. The per-face quantity $\nu_F$ and the cell-local
$s^T_F$ describe the same offset; the former is used in face-based statements such
as~\eqref{eq_jumpq}, the latter in cell-based ones such as~\eqref{eq_admissible}.

For $v \in \VDG$ and $F \subset \partial T$ we write $v_T(q_F)$ for the value at $q_F$ of
the affine extension of $v|_T$ to $\mathbb R^2$; this allows evaluation at $q_F$ even when $q_F\notin T$.
On an interior face $\jump{v(q_F)} = v_{T^+}(q_F) - v_{T^-}(q_F)$.
 Since each piece is linear,
\begin{equation}
  \jump{v(q_F)} = \jump{v}(m_F) + \nu_F\, |F|\, \jump{\partial_n v} .
  \label{eq_jumpq}
\end{equation}
The space of piecewise linears continuous at every $q_F$ is
\[
  \CRq = \{ v \in \VDG : \jump{v(q_F)} = 0 \ \ \forall F \in \Fi \}.
\]
Like $\CRm$, it has one degree of freedom per face, the value $v(q_F)$ (see Lemma \ref{lem_nodes_dof} in the Appendix).  Fig.~\ref{fig_CRq_visualize} visualizes a function $u\in \CRq.$
\begin{figure}[htb!]
\centering
\begin{tikzpicture}[scale=0.75, font=\small, lab/.style={inner sep=1.5pt}, vert/.style={black, line width=0.4pt}]
  \coordinate (V1) at (0.620,6.220);  \coordinate (V2) at (3.100,3.350);  \coordinate (V4) at (8.150,1.550);  \coordinate (V5) at (5.580,5.350);
  \coordinate (T1) at (0.620,8.100);  \coordinate (T2) at (5.580,7.200);  \coordinate (T3) at (3.100,5.750);
  \coordinate (M1) at (3.100,5.350);  \coordinate (M2) at (5.580,6.850);  \coordinate (M3) at (8.150,2.800);
  \coordinate (m0) at (4.340,4.350);  \coordinate (q0) at (2.534,5.258);
  \coordinate (mT) at (4.340,6.475);  \coordinate (mM) at (4.340,6.100);  \coordinate (q1) at (2.534,7.264);
  \draw[black, line width=0.4pt] (V1) -- (V2) -- (V4) -- (V5) -- cycle;
  \draw[black, line width=0.4pt] (V2) -- (V5);
  \foreach \p in {V1,V2,V4} \fill[black] (\p) circle (1.3pt);
  \node[lab,black!70] at (1.75,5.60) {$T$};
  \node[lab,black!70] at (5.6,3.1) {$T'$};
  \node[lab,black!70,below right=1pt and 1pt] at (3.45,3.63) {$F$};
  \draw[cQ!70, densely dotted, line width=0.6pt] (m0) -- (q0);
  \draw[cQ!70, densely dotted, line width=0.6pt] (3.752,6.098) -- (1.363,4.448) node[lab,cQ!80,below=1pt] {$\mathcal{L}_F$};
  \draw[vert] (V1) -- (T1);  \draw[vert] (V2) -- (T3);  \draw[vert] (V4) -- (M3);  \draw[vert] (V5) -- (T2);
  \fill[cQ!14] (3.100,5.350) -- (5.580,6.850) -- (3.258,7.621) -- (1.856,6.928) -- cycle;
  \draw[cQ!70!black, dashed, line width=0.5pt] (3.100,5.350) -- (5.580,6.850) -- (3.258,7.621) -- (1.856,6.928) -- cycle;
  \fill[black!32] (T1) -- (T2) -- (T3) -- cycle;  \draw[black, line width=0.5pt] (T1) -- (T2) -- (T3) -- cycle;
  \fill[black!32] (M1) -- (M2) -- (M3) -- cycle;  \draw[black, line width=0.5pt] (M1) -- (M2) -- (M3) -- cycle;
  \node[lab] at (3.9,6.75) {$u_T$};
  \node[lab] at (5.9,4.6) {$u_{T'}$};
  \draw[black!60, dotted, line width=0.5pt] (m0) -- (mM);
  \draw[cQ, line width=0.9pt, {Stealth[length=3pt]}-{Stealth[length=3pt]}] (mM) -- (mT);
  \draw[cQ, line width=0.5pt] (4.340,6.287) -- (5.72,7.05) node[lab,cQ,right=1pt] {$[u](m_F)$};
  \fill[cQ!30, fill opacity=0.55] (3.258,7.621) -- (2.071,8.016) -- (1.300,7.635) -- (1.856,6.928) -- cycle;
  \draw[cQ!70!black, dashed, line width=0.5pt] (3.258,7.621) -- (2.071,8.016) -- (1.300,7.635) -- (1.856,6.928) -- cycle;
  \node[lab,cQ!70!black] at (1.7,8.45) {$u_{T'}$ extended};
  \draw[cQ, line width=0.9pt] (3.258,7.621) -- (1.856,6.928);
  \draw[cQ, dotted, line width=0.6pt] (q0) -- (q1);
  \node[circle, draw=cQ, fill=white, line width=1pt, inner sep=1.6pt] at (q1) {};
  \draw[cQ, line width=0.5pt] (q1) -- (3.4,8.25) node[lab,cQ,right=1pt] {$u_T(q_F)=u_{T'}(q_F)$};
  \fill[black] (m0) circle (1.2pt);  \node[lab,below right=1pt and 2pt] at (m0) {$m_F$};
  \fill[black] (q0) circle (1.2pt);  \node[lab,below left=0pt and -1pt] at (q0) {$q_F$};
\end{tikzpicture}
\caption{A function $u\in CR(q)$ on two cells sharing the face $F$, drawn as a graph over the mesh.
The pieces $u_T$ and $u_{T'}$ (grey) jump across $F$. Extending the plane of $u_{T'}$ into $T$
(dashed outline), it meets $u_T$ along the solid red line, which passes over the continuity point
$q_F\in T$; its projection onto the mesh is $\mathcal{L}_F$. Continuity is imposed only there,
$u_T(q_F)=u_{T'}(q_F)$ in the notation of Section~\ref{sec_offsets}, not on $F$.}
\label{fig_CRq_visualize}
\end{figure}
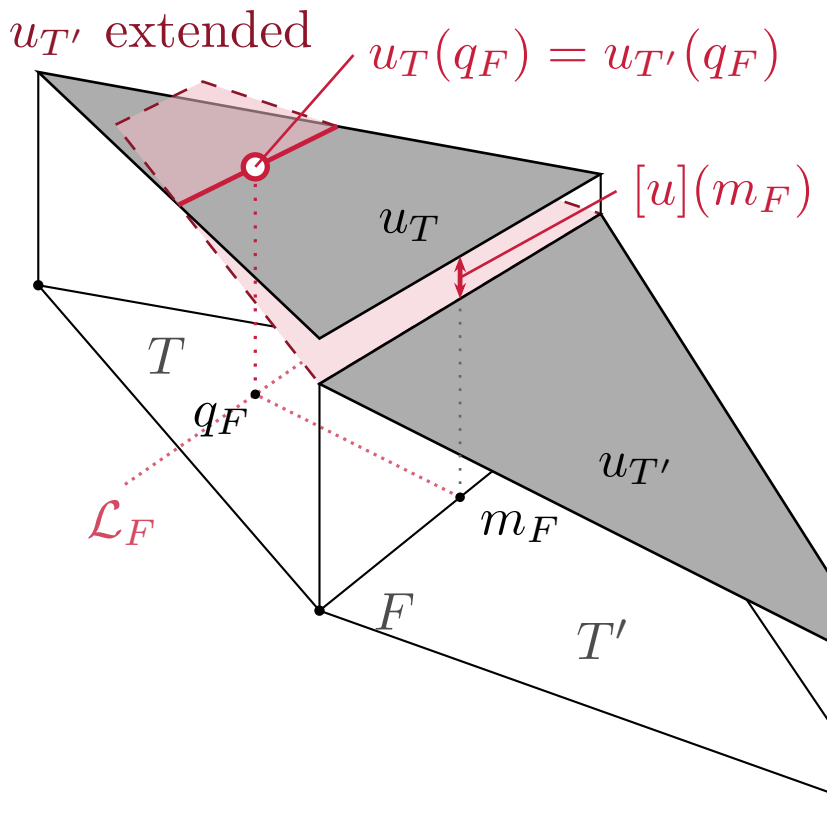

 On a cell
$T$ with faces $F_1, F_2, F_3$, the three continuity points span a triangle $Q_T$ with
vertices $q_{F_1}, q_{F_2}, q_{F_3}$ and signed area $|Q_T|$. They are vertices of
$Q_T$, not of $T$; on an obtuse cell one of them may lie outside $\overline T$
(Lemma~\ref{lem_offsets}(ii)). Here $\psi^T_F$ denotes
the barycentric coordinate of $q_F$ with respect to $Q_T$ (the affine function with
$\psi^T_F(q_G) = \delta_{FG}$), so that
\begin{equation}
  v|_T = \sum_{F \subset \partial T} v_T(q_F)\, \psi^T_F
  \qquad \text{for every } v \in \VDG .
  \label{eq_psi}
\end{equation}
For faces with $q_F = m_F$, and if all three faces of \(T\) are unshifted, then $\psi^T_F = \varphi_F|_T$ for every \(F\subset\partial T\).

\begin{figure}[htb]
\centering
\begin{tikzpicture}[scale=2.8, font=\small,
  pt/.style={circle,fill,inner sep=1.4pt},
  lab/.style={inner sep=1.5pt}]
  \coordinate (A) at (0,0);
  \coordinate (B) at (2,0);
  \coordinate (P) at (1,1.8);
  \coordinate (Q) at (1,-0.7);
  \coordinate (m) at (1,0);
  \coordinate (cT)  at (1,0.622);
  \coordinate (cTp) at (1,0.364);
  \coordinate (q)   at (1,0.441);   
  \fill[cT!12]  (A) -- (B) -- (P) -- cycle;
  \fill[cTp!14] (A) -- (B) -- (Q) -- cycle;
  \draw[cT!70!black,  line width=0.8pt] (A) -- (P) -- (B);
  \draw[cTp!70!black, line width=0.8pt] (A) -- (Q) -- (B);
  \draw[black, line width=1.1pt] (A) -- (B);
  \node[cT!60!black]  at (1.40,1.05) {$T$};
  \node[cTp!60!black] at (0.72,-0.20) {$T'$};
  \node[lab,below] at (1.62,-0.02) {$F$};
  \pic[draw=cT!70!black, angle radius=4.5mm, angle eccentricity=1.55, "$\phi^{T}_{F}$"]
      {angle = A--P--B};
  \pic[draw=cTp!70!black, angle radius=3.6mm, angle eccentricity=2.1, "$\phi^{T'}_{F}$"]
      {angle = B--Q--A};
  \draw[gray!60, dashed, line width=0.5pt] (1,-0.85) -- (1,1.95);
  \draw[cSeg, line width=2.4pt, line cap=round] (cTp) -- (cT);
  \draw[cSeg, line width=0.5pt] (0.90,0.364) -- (0.82,0.364) -- (0.82,0.622) -- (0.90,0.622);
  \node[lab, left, cSeg, align=right] at (0.80,0.493) {admissible\\[-1pt] points};
  \draw[-{Stealth[length=5pt]}, cTp!70!black] (1.55,0) -- (1.55,0.36)
       node[lab, right, cTp!70!black] {$n^{T'}_{F}$};
  \node[pt] at (m) {};   \node[lab, below left=2pt and -2pt] at (m) {$m_F$};
  \node[pt, cT!80!black]  at (cT)  {}; \node[lab, right=4pt, cT!80!black]  at (cT)  {$c_T$};
  \node[pt, cTp!80!black] at (cTp) {}; \node[lab, right=4pt, yshift=-2pt, cTp!80!black] at (cTp) {$c_{T'}$};
  \node[circle, draw=cQ, fill=white, line width=1pt, inner sep=1.8pt] at (q) {};
  \node[lab, right=5pt, yshift=3pt, cQ] at (q) {$q_F$};
\end{tikzpicture}
\caption{Continuity point on an interior face $F$ whose angle in $T'$ is obtuse. Both
circumcenters $c_T$, $c_{T'}$ lie on the perpendicular bisector of $F$ on the $T$ side;
the admissible points~\eqref{eq_admissible} form the segment between them. The minimal
offset of Definition~\ref{def_minimal} places $q_F$ at $c_{T'}$ plus a fraction
$\gamma_0$ of the segment ($\gamma_0 \approx 0.3$ in the picture).}
\label{fig_offsets}
\end{figure}
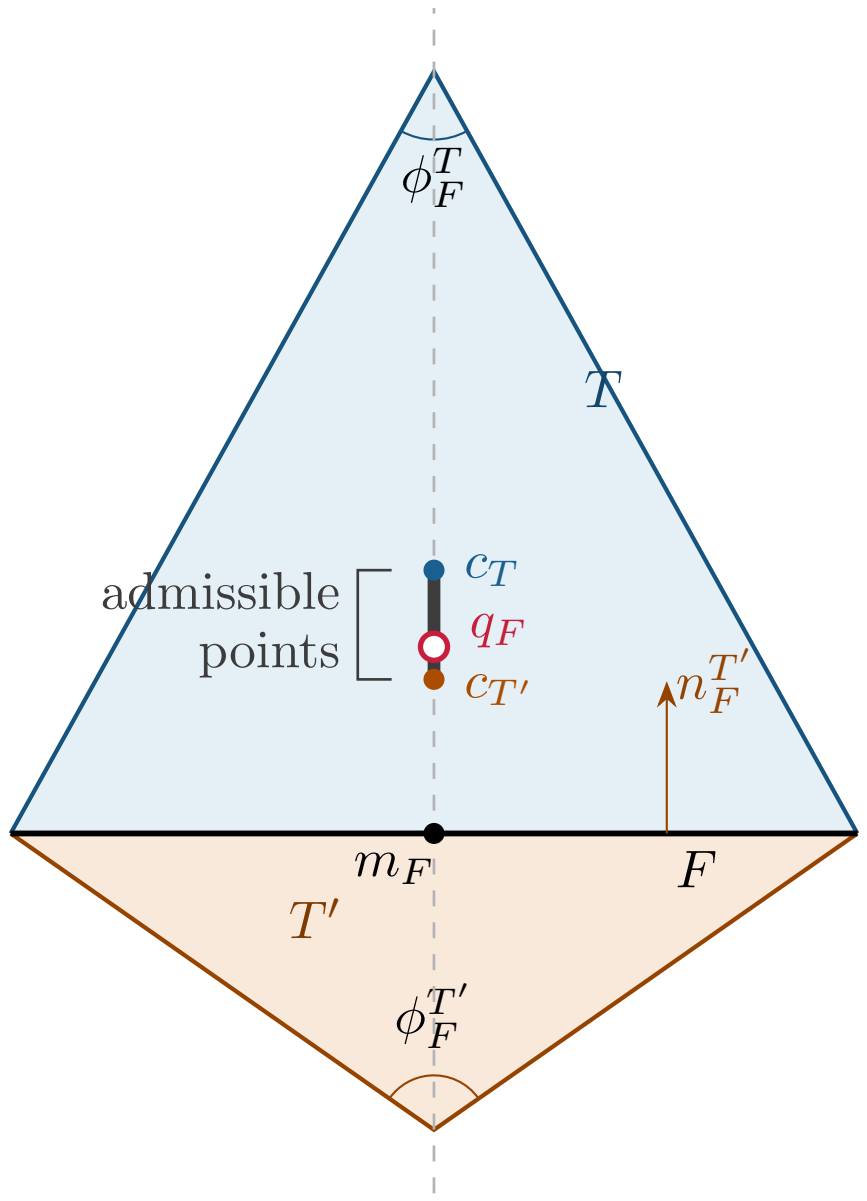

Theorem~\ref{thm_delaunay} below shows that the stiffness matrix of the method of
Section~\ref{sec_method} has nonpositive off-diagonal entries exactly when
\begin{equation}
  -\tfrac12 \cot\phi^{T'}_F \;\le\; s^T_F \;\le\; \tfrac12 \cot\phi^T_F
  \label{eq_admissible}
\end{equation}
on every interior face $F = \partial T \cap \partial T'$. The two endpoints
of~\eqref{eq_admissible} are the circumcenters of $T$ and $T'$, and the interval has
length
\begin{equation}
  L_F := \tfrac12 \bigl( \cot\phi^T_F + \cot\phi^{T'}_F \bigr)
  \label{eq_LF}
\end{equation}
in units of $|F|$. It is nonempty if and only if $\phi^T_F + \phi^{T'}_F \le \pi$, so
under (A) at most one of the two opposite angles is obtuse; see
Figure~\ref{fig_offsets}. It collapses to the single point $c_T = c_{T'}$ exactly when $\phi^T_F + \phi^{T'}_F = \pi$, and there every admissible offset has zero margin; under (A), the minimal offsets of Definition~\ref{def_minimal} give positive margins on shifted faces and at most one zero margin per cell. Hence $|Q_T|>0$ by Lemma~\ref{lem_nodes_dof}. The distance of $q_F$ from the two endpoints is measured by
the \emph{margins}
\begin{equation}
  \varrho^T_F := \tfrac12 \cot\phi^T_F - s^T_F , \qquad
  \varrho^{T'}_F := \tfrac12 \cot\phi^{T'}_F - s^{T'}_F , \qquad
  \varrho^T_F + \varrho^{T'}_F = L_F ;
  \label{eq_margin}
\end{equation}
$\varrho^T_F |F|$ is the distance from $q_F$ to the circumcenter of $T$ along the normal,
and~\eqref{eq_admissible} holds exactly when both margins are nonnegative.
 
\begin{definition}[Minimal offsets]
\label{def_minimal}
Fix $\gamma_0 \in (0, \tfrac12)$. The \emph{minimal offsets} are
\begin{enumerate}
\item[(i)] $\nu_F = 0$ if $F$ is a boundary face or if neither angle opposite $F$ is
  obtuse;
\item[(ii)] if $F = \partial T \cap \partial T'$ with $\phi^{T'}_F > \pi/2$,
  \[
    s^T_F = -\tfrac12 \cot\phi^{T'}_F + \gamma_0 L_F ,
  \]
  i.e.\ $q_F$ is placed at the circumcenter of $T'$ and moved a further fraction
  $\gamma_0$ of the admissible interval into $T$ (Figure~\ref{fig_offsets}).
\end{enumerate}
Faces with $\nu_F \ne 0$ are called \emph{shifted}.  
\end{definition}

\begin{lemma}
\label{lem_offsets}
Under (A) the minimal offsets have the following properties.
\begin{enumerate}
\item[(i)] They satisfy~\eqref{eq_admissible} on every interior face. On a shifted face
  $F = \partial T \cap \partial T'$ with $\phi^{T'}_F > \pi/2$ the margins are
  $\varrho^{T'}_F = \gamma_0 L_F$ and $\varrho^T_F = (1 - \gamma_0) L_F$; in particular both are
  at least $\gamma_0 L_F$.
\item[(ii)] If $\phi^T_F \le \pi/2$, then $q_F$ lies in the closed half-plane bounded by
  the line of $F$ on the side of $T$. If $T$ is non-obtuse, all three of its continuity
  points lie in $\overline T$.
\item[(iii)] If $q_F$ is shifted into $T$, it lies on the segment from $m_F$ to the
  circumcenter of $T$, strictly short of the circumcenter.
\item[(iv)] If no angle of the mesh is obtuse then no face is shifted, so $q_F = m_F$ for
  every face and $\CRq = \CRm$.
\end{enumerate}
\end{lemma}

\begin{proof}
(i) By construction $s^T_F$ lies in~\eqref{eq_admissible} at distance $\gamma_0 L_F$
from the lower endpoint and $(1 - \gamma_0) L_F$ from the upper one; by~\eqref{eq_margin}
the margins are these distances, and $\gamma_0 < \tfrac12$. (ii) A continuity point is moved only when one of the two opposite angles is obtuse, and then toward
the cell whose opposite angle is acute, so $q_F$ leaves the half-plane of $T$ only if
$\phi^T_F > \pi/2$. If $T$ is non-obtuse, its circumcenter lies in $\overline T$, and by
(iii) a continuity point shifted into $T$ lies on the segment from $m_F$ to the circumcenter, which is
in $\overline T$ by convexity; at an unshifted face $q_F = m_F \in \partial T$. (iii) The upper endpoint of~\eqref{eq_admissible}
is the circumcenter of $T$, and $s^T_F$ is strictly below it since $\gamma_0 < 1$.
(iv) is immediate from Definition~\ref{def_minimal}(i).
\end{proof}

Under (A) the mesh is a constrained Delaunay triangulation of $\Omega$
\cite[Lemma~8]{Shewchuk1997}, and no boundary face is encroached in the sense of
\cite{Shewchuk2002}. The proof of \cite[Lemma~1]{Shewchuk2002} then shows that the segment
from any point of a cell to its circumcenter lies in $\overline\Omega$. By~\eqref{eq_admissible},
if the offsets are admissible then $q_F$ lies on the segment from $m_F$ to the
circumcenter of $T$ or of $T'$, so $q_F \in \overline\Omega$.

Property (i) ensures that both margins on a shifted face are positive, as used in
Lemma~\ref{lem_nodes_dof}. Any other rule with (i)
gives the same monotonicity, symmetry, bounds and error estimate; properties (ii) and (iv) distinguish the minimal choice
from the midpoint rule. Placing $q_F$ at the midpoint
of the admissible interval shifts an interior face precisely
when $\phi_F^T \ne \phi_F^{T'}$, even if both angles are acute.
Under (A), the midpoint rule retains (iii), but need not
satisfy (ii) or (iv).

\subsection{Mass and load}
\label{sec_massload}

For an interior face $F = \partial T \cap \partial T'$ let $\mfm_F = \tfrac13 (|T| + |T'|)$,
and for a boundary face $\mfm_F =\int_\Omega \varphi_F= \tfrac13 |T|$. The
load weight of a face is one of
\begin{equation}
  b_F = \int_\Omega f\, \varphi_F
  \quad \text{(consistent load)}, \qquad
  b_F = \int_\Omega f\, \chi_F
  \quad \text{(nonnegative weights)},
  \label{eq_load}
\end{equation}
where $\chi_F$ is the indicator of $\operatorname{supp}\chi_F = K_{T,F} \cup K_{T',F}$, the
two subtriangles
\begin{equation}
  K_{T,F} := \operatorname{conv}(x_T \cup F), \qquad |K_{T,F}| = \tfrac13 |T| ,
  \label{eq_subtriangle}
\end{equation}
formed by $F$ and the centroid $x_T$ of its cells, so that $\int \chi_F = \mfm_F$.
In both cases $b_F = \ell_{T,F} + \ell_{T',F}$
with $\ell_{T,F} = \int_T f\varphi_F$, respectively $\int_T f\chi_F$, and in both cases
\begin{equation}
  \sum_{F \subset \partial T} \ell_{T,F} = \int_T f ,
  \label{eq_loadsum}
\end{equation}
since $\sum_F \varphi_F = 1$ on $T$ and the three subtriangles $K_{T,F}$ partition $T$.
Neither weight is a quadrature rule: both are exact integrals of $f$ against a weight of
total mass $\mfm_F$, and they differ only in how that mass is distributed.
Lemma~\ref{lem_loadweights} quantifies the difference.

The mass matrix is the exact one,
\begin{equation}
  \mfMt_{GF} := \int_\Omega \psi_F\, \varphi_G , \qquad F, G \in \Fh ,
  \label{eq_massmatrix}
\end{equation}
pairing the trial basis of $\CRq$ with the test basis of $\CRm$; it is computed in closed
form in Proposition~\ref{prop_mass}. No quadrature is used in either the mass or the load.

\subsection{The displacement field}
\label{sec_displacement}

The continuity points are displaced from the face midpoints by
\begin{equation}
  d_F := q_F - m_F = \nu_F\, |F|\, n \quad (F \in \Fi), \qquad d_F := 0 \quad (F \in \Fb),
  \label{eq_dF}
\end{equation}
and it is convenient to collect these into a single piecewise constant vector field on
$\Omega$. Since the subtriangles~\eqref{eq_subtriangle} partition each cell, the sets
$\operatorname{supp}\chi_F$ tile $\Omega$, and we define
\begin{equation}
  \dfield := \sum_{F \in \Fh} d_F\, \chi_F \;\in\; [L^\infty(\Omega)]^2 ,
  \qquad \dfield\big|_{K_{T,F}} = d_F .
  \label{eq_dfield}
\end{equation}
Thus $\dfield$ vanishes on the subtriangles of unshifted faces, and on the subtriangle of
a shifted face it equals the displacement $d_F$ of that face's continuity point.
By~\eqref{eq_admissible} and shape regularity,
$|d_F| = |\nu_F|\,|F| \le \tfrac12 \cot\theta_0\, h$, so
\begin{equation}
  \|\dfield\|_{L^2(\Omega)}^2 = \sum_{F \in \Fh} \mfm_F\, |d_F|^2
  \;\le\; \tfrac14 \cot^2\theta_0\; h^2\, |\Omega| ,
  \label{eq_dL2}
\end{equation}
and $\|\dfield\|_{L^2(\Omega)}$ is in general of exactly this order, since $|d_F| \ge \gamma_0
L_F |F|$ on every shifted face by Lemma~\ref{lem_offsets}(i). Averaging~\eqref{eq_dfield}
against a constant yields
\begin{equation}
  \int_\Omega \dfield = \sum_{F \in \Fh} \mfm_F\, d_F
  = \sum_{T \in \Th} |T|\, \bigl( x_{Q_T} - x_T \bigr) ,
  \label{eq_dmean}
\end{equation}
so $\dfield$ measures, cell by cell, the displacement of the centroid of $Q_T$ from the
centroid of $T$.

For the second-order $L^2$ estimate in Theorem~\ref{thm_error_L2}, we measure
$\dfield$ in the weaker norm
\begin{equation}
  \|\dfield\|_{\ast} := \sup\Bigl\{ \int_\Omega \dfield \cdot w \;:\;
  w \in H^1(\Omega)^2,\ \|w\|_{H^1(\Omega)} = 1 \Bigr\} .
  \label{eq_dstar}
\end{equation}
We therefore isolate the following hypothesis, which concerns the mesh and the offsets
only and involves neither the data nor the discrete solution.
\begin{itemize}
\item[(B)] There is $C_B$, independent of $h$, with
  $\displaystyle \|\dfield\|_{\ast} \;\le\; C_B\, h^2 .$
\end{itemize}

%% file: section_PGCR.tex
\section{Numerical Method}
\label{sec_method}

\subsection{Discontinuous Galerkin}
\label{sec_dg}

The $P_1$ incomplete interior penalty method with P0 penalty reads
\begin{align}
a_h(u_h,v_h)
 &= \sum_T \int_T \kappa \nabla u_h \cdot \nabla v_h
  - \sum_F \int_F \kappa \avg{\nabla u_h \cdot n}\, \jump{v_h}
  + \sum_F \int_F \sigma_F\, \Pi_F^0\jump{u_h}\; \Pi_F^0\jump{v_h}
  + \sum_T \int_T \mu\, u_h\, v_h , \label{eq_ip0_OG_1}
\\
\ell_h(v_h) &= \sum_T \int_T f\, v_h
  + \sum_{F \in \Fb} \int_F \sigma_F\, \Pi^0_F g\; \Pi^0_F v_h , \label{eq_ip0_OG_RHS}
\end{align}
with penalty parameters $\sigma_F > 0$. For piecewise linears
$\Pi^0_F\jump{u_h} = \jump{u_h}(m_F)$, so the penalty acts on the midpoint jump.

We consider the following variation, which differs from~\eqref{eq_ip0_OG_1} in the
penalty, the mass and the load:
\begin{align}
\tilde a_h(u_h,v_h)
 &= \sum_T \int_T \kappa \nabla u_h \cdot \nabla v_h
  - \sum_F \int_F \kappa \avg{\nabla u_h \cdot n}\, \jump{v_h}
  + \sum_F \int_F \sigma_F\, \jump{u_h(q_F)}\; \Pi_F^0 \jump{v_h}\notag
  \\
  &+ \mu \int_\Omega u_h\, \Pi v_h , \label{eq_ip0_CR_Z_1}
\\
\tilde\ell_h(v_h) &= \sum_T \int_T f\, \Pi v_h
  + \sum_{F \in \Fb} \int_F \sigma_F\, \Pi^0_F g\; \Pi^0_F v_h . \label{eq_ip0_CR_Z_RHS}
\end{align}
In the penalty, the trial jump is evaluated at the continuity point $q_F$ instead of the
midpoint;
on faces with $\nu_F = 0$ it coincides with that of~\eqref{eq_ip0_OG_1}.
By~\eqref{eq_jumpq}, $\jump{u(q_F)} = \jump{u}(m_F) + \nu_F|F|\jump{\partial_n u}$, and
the exact solution of~\eqref{eq_model} has $\jump{u} = 0$ and $\jump{\partial_n u} = 0$
on every interior face, so the penalty term is consistent for every choice of the
offsets $\nu_F$. In the mass and the load the test function enters only through its
projection $\Pi v_h$ onto $\CRz$: the load is $\int_\Omega f\,\Pi v_h$ and the mass is
$\mu\int_\Omega u_h\,\Pi v_h$, both exact integrals. In particular the method is exact
for affine solutions, and no quadrature is involved in either term; the price is that the
reduced mass matrix of Section~\ref{sec_matrix} is no longer diagonal, which
Proposition~\ref{prop_mass} and Corollary~\ref{cor_monotone} account for.

\subsection{Petrov--Galerkin Crouzeix--Raviart form}
\label{sec_pgcr}


The CR degrees of freedom are face averages \cite{ErnGuermond2021FEII}. The following method seeks $u_h \in \CRq$ with
$u_h(m_F)=\Pi_F^0 g$ on every boundary face $F$, such that
\begin{equation}
\sum_T \int_T \kappa \nabla u_h \cdot \nabla v
+ \mu \int_\Omega u_h\, v
= \tilde\ell_h(v)
\qquad \forall\, v \in \CRz .
\label{eq_PCR_1}
\end{equation}
Trial and test spaces differ, so~\eqref{eq_PCR_1} is a Petrov--Galerkin method; we refer
to it as PGCR. By Lemma~\ref{lem_offsets}(iv), on a mesh with no obtuse angle it is the
Crouzeix--Raviart method. The case $\mu = 0$ is admitted throughout.
The next proposition shows that~\eqref{eq_ip0_CR_Z_1}--\eqref{eq_ip0_CR_Z_RHS}
and~\eqref{eq_PCR_1} have the same solutions, and that the solution does not depend on
$\sigma_F$.

\begin{proposition}[DG $\leftrightarrow$ PGCR]
\label{prop_dg_pgcr}
Set $\sigma_F > 0$ on every face (no need to take it sufficiently large). Then $u_h \in \VDG$ satisfies
\begin{equation} 
  \tilde a_h(u_h, v_h) = \tilde\ell_h(v_h) \qquad \forall\, v_h \in \VDG
  \label{eq_modded_iipg0}
\end{equation}
if and only if $u_h \in \CRq$, with $u_h(m_F)=\Pi_F^0 g$ on every boundary face, and
$u_h$ solves~\eqref{eq_PCR_1}.
\end{proposition}

\begin{proof}
The functions $z_F$ ($F \in \Fi$), $\varphi_F$ ($F \in \Fb$) and $\varphi_G$
($G \in \Fi$) form a basis of $\VDG$. We first record the value of
$\tilde a_h(u_h, v_h) - \tilde\ell_h(v_h)$ for each basis function and an arbitrary
$u_h \in \VDG$, using~\eqref{eq_CRbasis} throughout.

\smallskip
\noindent Take $v_h = z_F$, $F = \partial T^+ \cap \partial T^-$ interior.
Since $z_F = \varphi_F$ on $T^+$ and $-\varphi_F$ on $T^-$, the volume term is
\[
  \kappa |F|\, \nabla u_h^+ \cdot n^{T^+}_F - \kappa |F|\, \nabla u_h^- \cdot n^{T^-}_F
  = \kappa |F|\, (\nabla u_h^+ + \nabla u_h^-) \cdot n
  = 2\kappa |F|\, \avg{\nabla u_h \cdot n}.
\]
On $F$, $\jump{z_F} = 2$, so the consistency term there is
$-2\kappa|F|\avg{\nabla u_h\cdot n}$; on every other face $\jump{z_F}$ has zero mean and
$\avg{\nabla u_h\cdot n}$ is constant, so the contribution is zero. Volume and
consistency cancel. The penalty term is $2\sigma_F|F|\,\jump{u_h(q_F)}$, since
$\Pi^0_{G}\jump{z_F} = 2\delta_{FG}$. The mass term and $\tilde\ell_h(z_F)$ vanish,
since $\Pi z_F = 0$ by~\eqref{eq_Pi}. Hence
\begin{equation}
  \tilde a_h(u_h, z_F) - \tilde\ell_h(z_F) = 2\sigma_F |F|\, \jump{u_h(q_F)}. \label{eq_zrows}
\end{equation}

\noindent Take $v_h = \varphi_F$, $F \subset \partial T$ a boundary face.
The volume term $\kappa|F|\,\nabla u_T\cdot n$ and the consistency term
$-\kappa|F|\,\nabla u_T\cdot n$ cancel. The penalty term is $\sigma_F|F|\,u_T(m_F)$ and
the data term is $\sigma_F|F|\, \Pi_F^0 g$. Mass and load vanish, since
$\Pi\varphi_F = 0$ for $F \in \Fb$ by~\eqref{eq_Pi}. Hence
\begin{equation}
  \tilde a_h(u_h, \varphi_F) - \tilde\ell_h(\varphi_F)
  = \sigma_F |F|\, \bigl(u_T(m_F) -  \Pi_F^0 g\bigr). \label{eq_brows}
\end{equation}

\noindent Take $v_h = \varphi_G$, $G$ interior.
$\jump{\varphi_G} = 0$ on $G$ and has zero mean on every other face, so
$\Pi^0_F\jump{\varphi_G} = 0$ on every face; the consistency and penalty terms vanish.
Since $\Pi\varphi_G = \varphi_G$ by~\eqref{eq_Pi},
\begin{equation}
  \tilde a_h(u_h, \varphi_G) - \tilde\ell_h(\varphi_G)
  = \sum_T \int_T \kappa \nabla u_h \cdot \nabla \varphi_G
  + \mu \int_\Omega u_h\, \varphi_G
  - \tilde\ell_h(\varphi_G), \label{eq_crrows}
\end{equation}
which is the residual of~\eqref{eq_PCR_1} at $v = \varphi_G$.

\smallskip
\noindent ($\Rightarrow$) Suppose $\tilde a_h(u_h, v_h) = \tilde\ell_h(v_h)$ for all
$v_h \in \VDG$. Then the left side of~\eqref{eq_zrows} is zero for every interior face,
so $\jump{u_h(q_F)} = 0$ and $u_h \in \CRq$. The left side of~\eqref{eq_brows} is zero
for every boundary face, so $u_h(m_F)=\Pi_F^0 g$ at the boundary midpoints $m_F$. The left side
of~\eqref{eq_crrows} is zero for every interior $G$, so~\eqref{eq_PCR_1} holds for
$v = \varphi_G$, and by linearity for all $v \in \CRz$.

\smallskip
\noindent ($\Leftarrow$) Suppose $u_h \in \CRq$, with $u_h(m_F)=\Pi_F^0 g$ at the boundary midpoints,
and $u_h$ solves~\eqref{eq_PCR_1}. Then the right side of~\eqref{eq_zrows} is zero since
$\jump{u_h(q_F)} = 0$; the right side of~\eqref{eq_brows} is zero since
$u_T(m_F) = \Pi_F^0 g$; and the right side of~\eqref{eq_crrows} is zero
since~\eqref{eq_PCR_1} holds for $v = \varphi_G \in \CRz$. So
$\tilde a_h(u_h, v_h) = \tilde\ell_h(v_h)$ for every basis function $v_h$, and by
linearity for all $v_h \in \VDG$.
\end{proof}

\begin{remark}[Implementation]
The method~\eqref{eq_ip0_CR_Z_1}--\eqref{eq_ip0_CR_Z_RHS} can be implemented as an
ordinary DG method on $\VDG$, with no continuity imposed across faces.   Proposition~\ref{prop_dg_pgcr}
then shows that the computed $u_h \in \VDG$ lies in $\CRq$, i.e.\ is continuous at every
$q_F$, for every $\sigma_F > 0$. Alternatively one may assemble~\eqref{eq_system}
directly, with one unknown per face and the element matrices of Theorem~\ref{thm_sym}
and Proposition~\ref{prop_mass}; both routes produce the same $u_h$. 
\end{remark}


\subsection{Matrix form of the PGCR method}
\label{sec_matrix}

Here we give the notation used to inspect the linear system arising from the PGCR method. Fix the unknowns of~\eqref{eq_PCR_1} to be $U_F = u_h(q_F)$, one per face,
with $U_F = \Pi_F^0 g$ on boundary faces, and take the rows of~\eqref{eq_PCR_1} to be its
equations tested with $\varphi_G$, one per interior face $G$. By~\eqref{eq_psi},
$u_T = \sum_{F \subset \partial T} U_F\, \psi^T_F$ and
$\nabla u_T = \sum_F U_F\, \nabla\psi^T_F$. Since
$\nabla\varphi_G|_T = \tfrac{|G|}{|T|}\, n^T_G$, the diffusion term of row $G$ receives
from $T$ the contribution $\kappa |G|\, n^T_G \cdot \nabla u_T$, so the element
diffusion matrix is
\begin{equation}
  (\A_T)_{GF} = \kappa\, |G|\; n^T_G \cdot \nabla\psi^T_F, \qquad G, F \subset \partial T,
  \label{eq_A_T}
\end{equation}
and the global matrix is $\A = \sum_T \A_T$, assembled face by face. By~\eqref{eq_psi}
the mass term of row $G$ is $\mu \int_\Omega u_h \varphi_G = \mu \sum_F \mfMt_{GF} U_F$
with $\mfMt$ from~\eqref{eq_massmatrix}, and the right-hand side is $b_G$.
Thus~\eqref{eq_PCR_1} is the square system
\begin{equation}
  (\A + \mu\, \mfMt)\, U = b ,
  \label{eq_system}
\end{equation}
in the unknowns at interior faces, with the boundary values moved to the right-hand
side. The mass matrix is not diagonal, but it is available in closed form from
Proposition~\ref{prop_mass} and has the same sparsity pattern as $\A$.

The ``row of face $G$'' and the ``off-diagonal entries of row $G$ coming
from $T$'' in what follows refer to $(\A_T)_{GF}$, $F \ne G$. Symmetry of $\A$ is not
evident from this description, since the test functions lie in $\CRz$ and the trial
functions in $\CRq$; it is proved in Theorem~\ref{thm_sym}. If all three faces of \(T\) are unshifted, then $\psi^T_F = \varphi_F|_T$, and $\A_T = \kappa\, \Smat_T$ with $\Smat_T$ the CR element
stiffness~\eqref{eq_S_T}.

\begin{proposition}[The consistent mass matrix]
\label{prop_mass}
Let $T \in \Th$ have $|Q_T| > 0$. Then the element mass matrix
$(\mfMt_T)_{GF} = \int_T \psi^T_F \varphi_G$ satisfies
\[
  \mfMt_T \;=\; \tfrac{|T|}{3}\,\bigl( I + \D_T \Smat_T \bigr)^{-1}
  \;=\; \tfrac{|T|}{3}\,\Bigl( I - \tfrac1\kappa\, \D_T \A_T \Bigr),
  \qquad
  (\mfMt_T)_{GF} = \tfrac{|T|}{3}\Bigl( \delta_{GF} + \tfrac{s^T_G}{\kappa} (\A_T)_{GF} \Bigr),
\]
with $\D_T = -\mathrm{diag}(s^T_F)$ as in Theorem~\ref{thm_sym}. Its rows sum to
$\tfrac{|T|}{3}$, so the rows of $\mfMt$ sum to $\mfm_G$. It is symmetric if and only if
the three offsets $s^T_F$ of the cell coincide; with the minimal offsets of
Definition~\ref{def_minimal} this fails on every cell having exactly one shifted face,
and
\[
  (\mfMt_T)_{GF} - (\mfMt_T)_{FG}
  = \tfrac{|T|}{3\kappa}\, (\A_T)_{GF}\, \bigl( s^T_G - s^T_F \bigr) .
\]
\end{proposition}

\begin{proof}
The product $\psi^T_F \varphi_G$ is quadratic and the three-point edge-midpoint rule is
exact for quadratics, so by~\eqref{eq_CRbasis}
$(\mfMt_T)_{GF} = \tfrac{|T|}{3} \sum_i \psi^T_F(m_i)\varphi_G(m_i) = \tfrac{|T|}{3}
\psi^T_F(m_G)$. Hence, for $w \in \mathcal P_1(T)$ with $U$ and $W$ the vectors of its
values at the continuity points and at the midpoints, \eqref{eq_psi} gives
$(\mfMt_T U)_G = \tfrac{|T|}{3}\sum_F \psi^T_F(m_G)\, w(q_F) = \tfrac{|T|}{3}\, w(m_G)$,
i.e.\ $\mfMt_T U = \tfrac{|T|}{3} W$. Theorem~\ref{thm_sym} gives
$U = (I + \D_T\Smat_T) W$, and since $U$ is arbitrary the first formula follows; the
second is $I - \D_T\Smat_T(I+\D_T\Smat_T)^{-1} = (I+\D_T\Smat_T)^{-1}$ together with
$\A_T = \kappa \Smat_T (I+\D_T\Smat_T)^{-1}$.

For the entries, $m_G = q_G + s^T_G|G| n^T_G$ by Definition~\ref{def_q} and $\psi^T_F$ is
affine with $\psi^T_F(q_G) = \delta_{FG}$, so
$\psi^T_F(m_G) = \delta_{FG} + s^T_G |G|\, n^T_G \cdot \nabla\psi^T_F
= \delta_{FG} + \tfrac{s^T_G}{\kappa} (\A_T)_{GF}$ by~\eqref{eq_A_T}. Row sums follow
from~\eqref{eq_psi} applied to $w \equiv 1$. Symmetry of $\mfMt_T$ is symmetry of
$(I+\D_T\Smat_T)^{-1}$, hence of $\D_T\Smat_T$, i.e.\ of
$(\D_T\Smat_T)_{GF} = -s^T_G (\Smat_T)_{GF}$; so $\mfMt_T$ is symmetric if and only if
\begin{equation}
  (\Smat_T)_{GF}\,\bigl( s^T_G - s^T_F \bigr) = 0
  \qquad \text{for every pair } F \ne G .
  \label{eq_masssym}
\end{equation}
By~\eqref{eq_S_T}, $(\Smat_T)_{GF} = \tfrac{|F||G|}{|T|}\, n^T_F \cdot n^T_G$ for
$F \ne G$, which vanishes precisely when $F \perp G$, that is when the angle of $T$
included between $F$ and $G$ is right. A triangle has at most one right angle, so at
most one off-diagonal pair of $\Smat_T$ vanishes, and the two surviving pairs
in~\eqref{eq_masssym} already force $s^T_1 = s^T_2 = s^T_3$. The displayed antisymmetry
is the entry formula together with the symmetry of $\A_T$ (Theorem~\ref{thm_sym}).
\end{proof}


By Proposition~\ref{prop_dg_pgcr}, the DG equations enforcing continuity at \(q_F\) and the boundary values leave the reduced system~\eqref{eq_system}, which is independent of the positive penalty parameters. These parameters therefore affect only the conditioning of the full DG system, for which the scaling \(\sigma_F=\alpha\kappa/h_F\) is recommended for conditioning purposes.

\subsection{Local conservation of the discrete solution}
\label{sec_conservation}

By Proposition~\ref{prop_dg_pgcr} the DG and PGCR methods have the same solution $u_h$,
so any conservation statement for $u_h$ holds for both. It is not read off from the DG
form~\eqref{eq_ip0_CR_Z_1} in the usual way, since its load is tested against $\Pi v_h$
and $\Pi 1_T \ne 1_T$. However, a locally conservative flux can be obtained from the
PGCR equations by the device of Marini \cite[\S3]{Marini1985}: the row
of~\eqref{eq_PCR_1} on a face is a sum of two contributions involving each cell
separately, and each is taken as that cell's flux.  For $\mu=0$ and piecewise constant $f$, the reconstructed
flux has the local Raviart--Thomas form of \cite{Marini1985}.


\begin{proposition}[Local conservation]
\label{prop_conservation}
Let $u_h$ be the solution of~\eqref{eq_PCR_1}, equivalently
of~\eqref{eq_ip0_CR_Z_1}--\eqref{eq_ip0_CR_Z_RHS}. For a cell $T$ and a face
$F \subset \partial T$ define the numerical flux out of $T$ through $F$ by
\begin{equation}
  |F|\, \widehat\jmath^{\,T}_F := -\kappa |F|\, \nabla u_T \cdot n^T_F
  + \ell_{T,F} - \mu \int_T u_h\, \varphi_F ,
  \label{eq_flux}
\end{equation}
with $\ell_{T,F}$ the cell contribution to the load weight of Section~\ref{sec_massload}.
Then on every interior face $F = \partial T \cap \partial T'$ the flux is single-valued,
$\widehat\jmath^{\,T}_F = -\widehat\jmath^{\,T'}_F$, and every cell satisfies the exact
balance
\begin{equation}
  \sum_{F \subset \partial T} |F|\, \widehat\jmath^{\,T}_F
  + \mu \int_T u_h = \int_T f .
  \label{eq_balance}
\end{equation}
\end{proposition}
\begin{proof}
Let $F = \partial T \cap \partial T'$ be an interior face. Taking $v = \varphi_F$
in~\eqref{eq_PCR_1} and using~\eqref{eq_CRbasis} and $b_F = \ell_{T,F} + \ell_{T',F}$
gives
\[
  \Bigl( \kappa|F|\,\nabla u_T \cdot n^T_F + \mu\!\int_T\! u_h \varphi_F - \ell_{T,F} \Bigr)
  + \Bigl( \kappa|F|\,\nabla u_{T'} \cdot n^{T'}_F + \mu\!\int_{T'}\! u_h \varphi_F - \ell_{T',F} \Bigr)
  = 0,
\]
that is, $|F|\,\widehat\jmath^{\,T}_F + |F|\,\widehat\jmath^{\,T'}_F = 0$.

Now fix a cell $T$ and sum~\eqref{eq_flux} over its faces:
\[
  \sum_{F \subset \partial T} |F|\, \widehat\jmath^{\,T}_F
  = -\kappa\, \nabla u_T \cdot \sum_{F \subset \partial T} |F|\, n^T_F
  + \sum_{F \subset \partial T} \ell_{T,F}
  - \mu \sum_{F \subset \partial T} \int_T u_h\, \varphi_F .
\]
The first sum vanishes since $\partial T$ is closed, the second equals $\int_T f$
by~\eqref{eq_loadsum}, and the third equals $\mu\int_T u_h$ since
$\sum_{F \subset \partial T} \varphi_F = 1$ on $T$.
\end{proof}
For each cell $T$, define the cell average of the discrete solution by
\begin{equation}
  \bar u_T := \frac{1}{|T|}\int_T u_h
  = u_T(x_T)
  = \frac13 \sum_{F \subset \partial T} u_T(m_F),
  \qquad
  \bar u_h|_T := \bar u_T,
  \label{eq_cellaverage}
\end{equation}
where $x_T$ is the cell centroid and $m_F$ is the midpoint of $F$.
The equalities follow from the affinity of $u_T$.

The piecewise constant function $\bar u_h$ preserves the integral
of $u_h$ on every cell. In particular, the reaction term in the
local balance~\eqref{eq_balance} is
$\mu\int_T u_h = \mu|T|\bar u_T$.
Section~\ref{sec_bounds} establishes bounds for these cell averages
under the hypotheses of the corresponding bound theorems.


%% file: section_PGCR_part2.tex
\section{Monotonicity, symmetry and positive definiteness}
\label{sec_analysis}

The analysis is carried out on the PGCR system~\eqref{eq_system}; by
Proposition~\ref{prop_dg_pgcr}, every statement below about the PGCR solution is a
statement about the DG solution. Theorems~\ref{thm_row}, \ref{thm_delaunay},
\ref{thm_sym}, \ref{thm_bounds}, and \ref{thm_bounds_mu0} use
hypothesis (A) only. The error estimates of Theorems~\ref{thm_error}
and~\ref{thm_error_L2} use (A) and~\eqref{eq_hcond}. The $L^2$ estimate also
assumes convexity of $\Omega$ and the displacement condition (B) of
Section~\ref{sec_displacement}.

\subsection{M-matrix property of the PGCR linear system}
\label{sec_monotone}

Within this subsection we use local labels on a cell $T$: $a_1, a_2, a_3$ are its
vertices in counterclockwise order, $F_i$ the face opposite $a_i$, $m_i = m_{F_i}$ its
midpoint, $\phi_i = \phi^T_{F_i}$ the angle at $a_i$, $n_i = n^T_{F_i}$, and $t_i$ the
unit tangent to $F_i$ obtained by rotating $n_i$ counterclockwise by $90^\circ$, so that
$t_3 = (a_2 - a_1)/|F_3|$. Further $q_i = q_{F_i}$, $s_i = s^T_{F_i}$ and
$\psi_i = \psi^T_{F_i}$, so that $(\A_T)_{ij} = \kappa |F_i|\, n_i \cdot \nabla\psi_j$
by~\eqref{eq_A_T}.

\begin{theorem}[Row criterion]
\label{thm_row}
The off-diagonal entries of row $F_3$ of $\A_T$ are
\[
  (\A_T)_{31} = \kappa |F_3|\, \frac{t_3 \cdot (q_2 - q_3)}{2|Q_T|}, \qquad
  (\A_T)_{32} = \kappa |F_3|\, \frac{t_3 \cdot (q_3 - q_1)}{2|Q_T|}.
\]
If $|Q_T| > 0$, which holds under the hypotheses of Lemma~\ref{lem_nodes_dof} and in
particular under (A) with the minimal offsets, both are nonpositive if and only if
\[
  t_3 \cdot q_2 \;\le\; t_3 \cdot q_3 \;\le\; t_3 \cdot q_1 ,
\]
that is, the projection of $q_3$ onto the line of $F_3$ lies between the projections
of the other two continuity points. Rows $F_1$ and $F_2$ are obtained by relabeling the
vertices.
\end{theorem}

\begin{proof}
Recall that for any triangle $P = (p_1, p_2, p_3)$ with signed area
$|P| = \tfrac12\det(p_2 - p_1, p_3 - p_1) > 0$, the affine function $\chi_1$ with
$\chi_1(p_j) = \delta_{1j}$ has gradient $\nabla\chi_1 = R(p_3 - p_2)/(2|P|)$, where $R$
is rotation by $90^\circ$ counterclockwise; equivalently
$\nabla\chi_1 = -\tfrac{|p_3 - p_2|}{2|P|}\,\nu$ with $\nu$ the unit normal to the side
$p_2 p_3$ pointing away from $p_1$ \cite{ErnGuermond2021}. Applied to $P = Q_T$, with
$\chi_i = \psi_i$, this gives $\nabla\psi_1 = R(q_3 - q_2)/(2|Q_T|)$ and
$\nabla\psi_2 = R(q_1 - q_3)/(2|Q_T|)$. Since $t_3 = R n_3$ and $R^T = -R$, we have
$n_3 \cdot Rw = -t_3 \cdot w$ for every vector $w$, so
\[
  n_3 \cdot \nabla\psi_1 = \frac{t_3 \cdot (q_2 - q_3)}{2|Q_T|}, \qquad
  n_3 \cdot \nabla\psi_2 = \frac{t_3 \cdot (q_3 - q_1)}{2|Q_T|}.
\]
Multiplying by $\kappa |F_3|$ gives the entries, and the sign statement follows for
$|Q_T| > 0$.
\end{proof}


\begin{theorem}[Characterization of admissible offsets]
\label{thm_delaunay}
Let the continuity points $q_F$ be as in Definition~\ref{def_q}, so that each $q_F$ is
displaced from $m_F$ only along the normal of $F$.
\begin{enumerate}
\item[(i)] For a cell $T$ with $|Q_T| > 0$, all three rows of the element matrix $\A_T$
  have nonpositive off-diagonals if and only if $2 s^T_F \le \cot\phi^T_F$ for every
  face $F$ of $T$, i.e.\ if and only if $\varrho^T_F \ge 0$ for every face $F$ of $T$.
\item[(ii)] Admissible offsets, i.e.\ offsets for which (i) holds on every cell, exist if and
  only if every interior face satisfies $\phi^T_F + \phi^{T'}_F \le \pi$ and every boundary
  face has opposite angle at most $\pi/2$; in particular they exist under (A).
  On an interior face $F = \partial T \cap \partial T'$ the admissible $q_F$ form the
  segment joining the circumcenters of $T$ and $T'$, i.e.\ \eqref{eq_admissible}; on a
  boundary face $q_F = m_F$ is admissible if and only if $\phi^T_F \le \pi/2$.
\end{enumerate}
Strict inequality in (i) gives strictly negative couplings; equality gives a zero
coupling.
\end{theorem}

\begin{proof}
(i) Consider row $F_3$ of $\A_T$ in the notation of Theorem~\ref{thm_row}. Since
$q_3 - m_3$ is parallel to $n_3$ and hence orthogonal to $t_3$,
\[
  t_3 \cdot q_3 = t_3 \cdot m_3 = t_3 \cdot a_1 + \tfrac12 |F_3| .
\]
For $q_2$, the displacement $q_2 - m_2 = -s_2 |F_2| n_2$ is along the inward normal of
$F_2$, and $t_3 \cdot (-n_2) = \sin\phi_1$ because $F_2$ meets $F_3$ at $a_1$ in the
angle $\phi_1$; together with $t_3 \cdot (m_2 - a_1) = \tfrac12 |F_2| \cos\phi_1$ this
gives
\[
  t_3 \cdot q_2 = t_3 \cdot a_1 + \tfrac12 |F_2| \cos\phi_1 + s_2\, |F_2| \sin\phi_1 .
\]
By the law of sines $|F_2| = |F_3| \sin\phi_2 / \sin\phi_3$, and
$\sin\phi_3 = \sin(\phi_1 + \phi_2)$. Hence $t_3 \cdot q_2 \le t_3 \cdot q_3$ is
equivalent to
\[
  \sin\phi_2 \cos\phi_1 + 2 s_2 \sin\phi_1 \sin\phi_2
  \;\le\; \sin\phi_1 \cos\phi_2 + \cos\phi_1 \sin\phi_2 ,
\]
that is, to $2 s_2 \le \cot\phi_2$. By the mirror symmetry of the configuration,
$t_3 \cdot q_3 \le t_3 \cdot q_1$ is equivalent to $2 s_1 \le \cot\phi_1$. By
Theorem~\ref{thm_row}, row $F_3$ has nonpositive off-diagonals if and only if
$2 s_1 \le \cot\phi_1$ and $2 s_2 \le \cot\phi_2$; the offset $s_3$ of the row's own
face plays no role. The same argument for rows $F_1$ and $F_2$ gives the conditions
$2 s_2 \le \cot\phi_2$, $2 s_3 \le \cot\phi_3$ and $2 s_3 \le \cot\phi_3$,
$2 s_1 \le \cot\phi_1$ respectively, so all three rows of $\A_T$ have nonpositive
off-diagonals if and only if $2 s_i \le \cot\phi_i$ for $i = 1, 2, 3$.

(ii) On an interior face $F = \partial T \cap \partial T'$ one has $s^{T'}_F = -s^T_F$,
so the two cells together require~\eqref{eq_admissible}. This interval is nonempty if and
only if $\cot\phi^T_F + \cot\phi^{T'}_F \ge 0$, which is $\phi^T_F + \phi^{T'}_F \le \pi$.
Its endpoints place $q_F$ at distance $\tfrac12 |F| \cot\phi^T_F$ from $m_F$ inside $T$,
respectively $\tfrac12 |F| \cot\phi^{T'}_F$ inside $T'$, which by the inscribed angle
theorem are the two circumcenters. On a boundary face $s^T_F = 0$, which requires
$\cot\phi^T_F \ge 0$, i.e.\ $\phi^T_F \le \pi/2$. Offsets in~\eqref{eq_admissible} with
at most one zero margin per cell have $|Q_T| > 0$ by Lemma~\ref{lem_nodes_dof}, so (i)
applies to them.
\end{proof}

\begin{corollary}[M-matrix property of the PGCR linear system]
\label{cor_monotone}
Assume (A), the minimal offsets of Definition~\ref{def_minimal}, $\mu \ge 0$, and the
mass sign condition
\begin{equation}
  \kappa + \tfrac{\mu |T|}{3}\, s^T_F \;\ge\; 0
  \qquad \text{for every } T \in \Th \text{ and } F \subset \partial T .
  \label{eq_masssign}
\end{equation}
Then $\A + \mu\mfMt$ has nonpositive off-diagonal entries and nonnegative row sums,
at least $\mu\,\mfm_G$, and is a nonsingular M-matrix with
$(\A + \mu\mfMt)^{-1} \ge 0$ entrywise \cite{Varga}. Condition~\eqref{eq_masssign} holds
whenever
\begin{equation}
  \mu\, h^2 \;\le\; \frac{12\,\kappa}{\cot\theta_0} ,
  \label{eq_masssign_h}
\end{equation}
and in particular for all $h$ when $\mu = 0$; it is checkable cell by cell at assembly.
\end{corollary}

\begin{proof}
By Proposition~\ref{prop_mass}, for $F \ne G$ the element entry of $\A + \mu\mfMt$ is
\[
  (\A_T)_{GF} + \mu (\mfMt_T)_{GF}
  = (\A_T)_{GF}\Bigl( 1 + \tfrac{\mu|T|}{3\kappa}\, s^T_G \Bigr) ,
\]
and $(\A_T)_{GF} \le 0$ by Theorem~\ref{thm_delaunay}, so~\eqref{eq_masssign} makes it
nonpositive; two distinct faces lie in at most one common cell, so the same holds for
$\A + \mu\mfMt$. Constants belong to $\CRq$ and have zero gradient, so by~\eqref{eq_A_T}
every row of the full matrix $\A$ sums to zero, while the rows of $\mfMt$ sum to $\mfm_G$
by Proposition~\ref{prop_mass}. Moving the boundary unknowns to the right-hand side
removes nonpositive entries from each row, so the rows of the reduced matrix sum to at
least $\mu\,\mfm_G \ge 0$, with strict positivity for $\mu > 0$; a $Z$-matrix admitting a
positive vector with positive image is a nonsingular M-matrix. For $\mu = 0$ the reduced
$\A$ is instead positive definite: at most one face of each cell has zero margin
(Lemma~\ref{lem_nodes_dof}), so every $U_T^T \A_T U_T \ge 0$ by
Theorem~\ref{thm_coercive}, hence $U^T \A U \ge 0$ by the assembly
$\A = \sum_T \A_T$; equality forces every cell term to vanish, so $\nabla u_T = 0$ on
every cell, and a function of $\CRq$ that is constant on every cell and vanishes at the
boundary continuity points is zero. Since $\A$ is symmetric for $\mu = 0$
(Theorem~\ref{thm_sym}), it is then a Stieltjes matrix, hence again a nonsingular
M-matrix. For~\eqref{eq_masssign_h}, $|s^T_F| \le \tfrac12\cot\theta_0$
by~\eqref{eq_admissible} and shape regularity, and $|T| \le \tfrac12 h^2$.
\end{proof}

\begin{remark}
\label{rem_lumping}
On an unshifted face $s^T_F = 0$, so on a cell with no shifted face
Proposition~\ref{prop_mass} gives $\mfMt_T = \tfrac{|T|}{3} I$: the consistent
Crouzeix--Raviart mass matrix is already diagonal, and consistent and lumped mass
coincide. Mass lumping is therefore not an issue of the Crouzeix--Raviart space at all;
it is entirely an artifact of the shifted faces, and by Lemma~\ref{lem_offsets}(iv) it
disappears on a non-obtuse mesh. On a cell with exactly one shifted face the three
offsets do not coincide, so by Proposition~\ref{prop_mass} $\mfMt_T$ is not symmetric
there.

Replacing $\mfMt$ by the lumped matrix $\mathrm{diag}(\mfm_G)$ makes~\eqref{eq_masssign}
unnecessary and $\A + \mu\mfM$ symmetric, at the cost of the exactness of the mass term:
the lumped row differs from the consistent one by
$\mu\sum_{T}\tfrac{|T|}{3}\,s^T_F |F|\, n^T_F \cdot \nabla u_T = O(\mu \nu_F h^3)$, which
is a load perturbation of density $O(\mu h)$ and, unlike the difference between the two
load weights of~\eqref{eq_load} (Lemma~\ref{lem_loadweights}), does not cancel cellwise.
This is why the mass is taken exactly here.
\end{remark}

\begin{remark}
For $\nu_F \equiv 0$ the method is the Crouzeix--Raviart method. Standard CR requires non-obtuse triangles for its diffusion matrix to have the required signs; shifting the continuity points extends this property to meshes satisfying (A), which may contain obtuse triangles.
\end{remark}

\subsection{Symmetry and positive definiteness of the reduced diffusion matrix}
\label{sec_symcoer} 
The diffusion part of~\eqref{eq_PCR_1} pairs a trial function in $\CRq$ with a test
function in $\CRz$, so its matrix $\A$ of Section~\ref{sec_matrix} has no reason to be
symmetric a priori. It defines the bilinear form
\[
  (U, V) \;\mapsto\; V^T \A\, U , \qquad U = (u(q_F))_F,\ V = (v(q_F))_F ,
\]
i.e.\ a form on pairs of functions in $\CRq$. For $v \in \CRq$ we write
$\mathcal E v \in \CRm$ for the CR function with $(\mathcal E v)(m_F) = v(q_F)$;
the diffusion term of~\eqref{eq_PCR_1} tested with
$\mathcal E v$ is exactly $V^T \A\, U$. Theorem~\ref{thm_sym} shows that this form is
symmetric and identifies it cell by cell as a weighted gradient product.
By Theorem~\ref{thm_coercive}, two positive margins per cell suffice for positive
definiteness on the subspace with zero boundary nodal values.
Under (A) with the minimal offsets, the reduced diffusion matrix is therefore
Stieltjes (Corollary~\ref{cor_stieltjes}).

\begin{theorem}[Symmetry and energy identity]
\label{thm_sym}
Let $T$ be a cell with $|Q_T| > 0$, which holds under the hypotheses of
Lemma~\ref{lem_nodes_dof}, and let $u, v \in \mathcal P_1(T)$ with
$U = (u(q_F))_{F \subset \partial T}$ and $V = (v(q_F))_{F \subset \partial T}$. Then
\[
  V^T \A_T U = \kappa\, \nabla v^T \M_T \nabla u, \qquad
  \M_T = |T|\, I - \sum_{F \subset \partial T} s^T_F\, |F|^2\, n^T_F (n^T_F)^T .
\]
In particular $\A_T$, and hence $\A = \sum_T \A_T$, is symmetric. Equivalently, with
$\Smat_T$ the CR element stiffness~\eqref{eq_S_T} and
$W = (u(m_F))_{F \subset \partial T}$ the midpoint values of $u$, one has
$U = (I + \D_T \Smat_T) W$ and
\[
  \A_T = \kappa\, \Smat_T (I + \D_T \Smat_T)^{-1}, \qquad
  \D_T = -\mathrm{diag}(s^T_F),
\]
the inverse existing by the hypothesis $|Q_T| > 0$.
\end{theorem}

\begin{proof}
By~\eqref{eq_A_T}, $(\A_T U)_F = \kappa |F|\, n^T_F \cdot \nabla u$. Since $v$ is linear
and $q_F = m_F - s^T_F |F| n^T_F$,
\[
  V_F = v(q_F) = v(m_F) - s^T_F\, |F|\, n^T_F \cdot \nabla v .
\]
Hence
\[
  V^T \A_T U
  = \kappa \sum_F v(m_F)\, |F|\, n^T_F \cdot \nabla u
  - \kappa \sum_F s^T_F\, |F|^2\, (n^T_F \cdot \nabla v)(n^T_F \cdot \nabla u) .
\]
The midpoint rule is exact for the linear function $v$ on each face, so
$\sum_F v(m_F)\, |F|\, n^T_F = \int_{\partial T} v\, n = \int_T \nabla v = |T|\, \nabla v$,
and the first sum is $|T|\, \nabla v \cdot \nabla u$. The second sum is
$\nabla v^T \bigl( \sum_F s^T_F |F|^2 n^T_F (n^T_F)^T \bigr) \nabla u$. Together,
\[
  V^T \A_T U
  = \kappa\, \nabla v^T \Bigl( |T|\, I - \sum_{F \subset \partial T} s^T_F |F|^2\, n^T_F (n^T_F)^T \Bigr) \nabla u
  = \kappa\, \nabla v^T \M_T \nabla u .
\] Since $|Q_T| > 0$, every $U \in \mathbb R^3$ is the vector of continuity-point values
of some $u \in \mathcal P_1(T)$, so the identity holds for all $U, V \in \mathbb R^3$.
By~\eqref{eq_psi} the gradient depends on those values through one and the same linear
map $U \mapsto \nabla u = \sum_F U_F \nabla\psi^T_F$, for $u$ and for $v$ alike; the
identity therefore exhibits $\A_T$ as the congruence of the symmetric $\M_T$ by that map,
so $\A_T$ is symmetric.

For the matrix form, the gradient of a linear function with midpoint values $W$ is
$\nabla w = \sum_G W_G \tfrac{|G|}{|T|} n^T_G$, so $|F|\, n^T_F \cdot \nabla w = (\Smat_T W)_F$.
Applying $V_F = v(m_F) - s^T_F |F| n^T_F \cdot \nabla v$ to $u$ gives
$U = W - \mathrm{diag}(s^T_F)\, \Smat_T W = (I + \D_T \Smat_T) W$, while
$\A_T U = \kappa \Smat_T W$. Eliminating $W$ gives the formula. The map $W \mapsto U$ is
invertible exactly when the three values $w(q_F)$ determine the affine function, that is,
when $|Q_T| > 0$.
\end{proof}


\begin{theorem}[Positivity of the element diffusion form]
\label{thm_coercive}
With the margins $\varrho^T_F$ of~\eqref{eq_margin}, for every cell $T\in \Th$,
\[
  \M_T = \sum_{F \subset \partial T} \varrho^T_F\, |F|^2\, n^T_F (n^T_F)^T ,
  \qquad\text{hence}\qquad
  U^T \A_T U = \kappa \sum_{F \subset \partial T} \varrho^T_F\, |F|^2\, (n^T_F \cdot \nabla u_T)^2
\]
for every $u \in \mathcal P_1(T)$ with $U = (u(q_F))_{F \subset \partial T}$.
If the offsets are admissible on the faces of $T$, then every
  $\varrho^T_F \ge 0$, so $U^T \A_T U \ge 0$, with equality only if
  $n^T_F \cdot \nabla u_T = 0$ on every face with $\varrho^T_F > 0$; in particular
  $U^T \A_T U > 0$ for every nonconstant $u$ whenever two faces of $T$ have positive
  margin.
\end{theorem}

\begin{proof}
For $w \in \mathcal P_1(T)$ the cotangent formula from \cite{XuZikatanov1999}
gives $\int_T |\nabla w|^2 = \tfrac12 \sum_i \cot\phi_i\, (w(a_j) - w(a_k))^2$, where
$a_j, a_k$ are the endpoints of $F_i$. Since $w(a_j) - w(a_k) = \nabla w \cdot (a_j - a_k)$
and $|\nabla w \cdot (a_j - a_k)| = |F_i|\, |t_i \cdot \nabla w|$, this says
$|T|\, I = \tfrac12 \sum_i \cot\phi_i\, |F_i|^2\, t_i t_i^T$. Taking the trace,
$\sum_i \cot\phi_i\, |F_i|^2 = 4|T|$. With $n_i n_i^T = I - t_i t_i^T$,
\[
  \tfrac12 \sum_i \cot\phi_i\, |F_i|^2\, n_i n_i^T
  = \tfrac12 \sum_i \cot\phi_i\, |F_i|^2\, I - |T|\, I = |T|\, I .
\]
Substituting this identity into the formula for $J_T$ in Theorem~\ref{thm_sym} gives the stated sum, and the
energy identity of Theorem~\ref{thm_sym} with $v = u$ gives the expression for
$U^T \A_T U$.

By Theorem~\ref{thm_delaunay}(i) every $\varrho^T_F \ge 0$, so each term of the sum is
nonnegative. If two faces have positive margin, their normals are linearly independent,
so $U^T \A_T U = 0$ forces $\nabla u_T = 0$.
\end{proof}



\begin{corollary}[Unique solvability of the DG system]
\label{cor_stieltjes}
Under the assumptions of Corollary~\ref{cor_monotone}, the DG system
\eqref{eq_ip0_CR_Z_1}--\eqref{eq_ip0_CR_Z_RHS} is uniquely solvable
for every $\sigma_F > 0$. For $\mu = 0$, the reduced matrix $\A$
is symmetric positive definite and hence Stieltjes; for $\mu > 0$,
$\A + \mu\mfMt$ is generally nonsymmetric.
\end{corollary}

\begin{proof}
Unique solvability follows from Corollary~\ref{cor_monotone} and
Proposition~\ref{prop_dg_pgcr}. The matrix properties follow from
Theorems~\ref{thm_sym} and~\ref{thm_coercive} and
Proposition~\ref{prop_mass}.
\end{proof}


%% file: section_bound_preserving.tex
\section{Bound preservation}
\label{sec_bounds}
In this section we examine the bound preservation feature of PGCR scheme, and due to the equivalence established in Proposition~\eqref{prop_dg_pgcr}, of the associated DG problem~\eqref{eq_modded_iipg0}.

	We examine bound preservation for the PGCR system with either load
in \eqref{eq_load}. For the consistent load, Proposition~\eqref{prop_dg_pgcr} gives equivalence
with the DG problem \eqref{eq_modded_iipg0}. For the nonnegative-weight load, replace
the volume load in \eqref{eq_ip0_CR_Z_RHS} by
\[
  \sum_{G\in\Fh^i}
  \left(\int_\Omega f\chi_G\right)\{v_h\}(m_G).
\]
The argument of Proposition~\eqref{prop_dg_pgcr} then gives the corresponding
DG--PGCR equivalence.

\begin{theorem}[Bounds at the continuity points]
\label{thm_bounds}
Assume (A) with the minimal offsets of Definition~\ref{def_minimal}, $\mu > 0$, the mass sign
condition~\eqref{eq_masssign}, $\mu a \le f \le \mu b$ and $g \in [a, b]$.
\begin{enumerate}
\item[(i)] With the nonnegative-weight load in~\eqref{eq_load}, for every face $F\in \Fh$, we have $u_h(q_F) \in [a, b]$.

\item[(ii)] With the consistent load in~\eqref{eq_load}, for every face $F\in \Fh$, we have $u_h(q_F) \in [a - \delta, b + \delta]$, where
  $\delta = \frac{1}{4\mu} \max_G \operatorname{osc}_{\omega_G} f$,  
  $\operatorname{osc}_{\omega} f = \operatorname*{ess\,sup}_{\omega} f - \operatorname*{ess\,inf}_{\omega} f$, and $\omega_G$ is
  the union of the cells containing $G\in \Fh$.
\end{enumerate}
\end{theorem}

\begin{proof}
Let $u^\ast = \max_{F\in \Fh} u_h(q_F)$. If the maximum is attained at a boundary face,
$u^\ast = \Pi_F^0 g \le b$. Otherwise it is attained at an interior face $G$. Every row of
$\A$ sums to zero (Corollary~\ref{cor_monotone}) and every row of $\mfMt$ sums to
$\mfm_G$ (Proposition~\ref{prop_mass}), so row $G$ of~\eqref{eq_system} reads
\[
  \sum_{F \ne G} \bigl( \A + \mu\mfMt \bigr)_{GF} (U_F - u^\ast)
  + \mu\, \mfm_G\, u^\ast = b_G ,
\]
where the sum runs over all faces, boundary faces included. Every term of the sum is
$\ge 0$, since $(\A + \mu\mfMt)_{GF} \le 0$ by~\eqref{eq_masssign} and
Corollary~\ref{cor_monotone}, and $U_F \le u^\ast$; so $\mu\, \mfm_G\, u^\ast \le b_G$.
In (i), $\chi_G \ge 0$ and $\int \chi_G = \mfm_G$, so $b_G \le \mu b\, \mfm_G$ and
$u^\ast \le b$. In (ii), on each cell $\int_T \varphi_G = |T|/3$ and
$\int_T \varphi_G^- = |T|/12$, where $\varphi_G^-$ is the negative part of $\varphi_G$;
with $c = \operatorname*{ess\,sup}_{\omega_G} f$,
\[
  b_G = c\, \mfm_G + \int (f - c)\, \varphi_G
  \le c\, \mfm_G + \int (c - f)\, \varphi_G^-
  \le \mfm_G \Bigl( \operatorname*{ess\,sup}_{\omega_G} f + \tfrac14 \operatorname{osc}_{\omega_G} f \Bigr)
  \le \mfm_G \bigl( \mu b + \tfrac14 \operatorname{osc}_{\omega_G} f \bigr),
\]
so $u^\ast \le b + \delta$.

The lower bound follows in the same way: at a minimum $u_\ast$ attained at an interior
face $G$, every term of the sum is less than or equal to zero, so $\mu\, \mfm_G\, u_\ast \ge b_G$, and
$b_G \ge \mu a\, \mfm_G$ in (i), respectively
$b_G \ge \mfm_G \bigl( \mu a - \tfrac14 \operatorname{osc}_{\omega_G} f \bigr)$ in (ii),
by the same estimates with $c = \operatorname*{ess\,sup}_{\omega_G} f$.
\end{proof}  

For $\mu = 0$ the hypothesis $\mu a \le f \le \mu b$ degenerates to $f \equiv 0$, as it
must: the continuous problem~\eqref{eq_model} with $\mu = 0$ and $f \ne 0$ does not
confine $u$ to the range of its data either. The correct statement there is one-sided,
and the same argument gives it. Note that~\eqref{eq_masssign} is vacuous for $\mu = 0$.

\begin{theorem}[Discrete maximum principle, $\mu = 0$]
\label{thm_bounds_mu0}
Assume (A) with the minimal offsets of Definition~\ref{def_minimal}, $\mu = 0$, and the
nonnegative-weight load
of~\eqref{eq_load}. If $f \ge 0$ a.e.\ then
\[
  u_h(q_F) \;\ge\; \min_{G \in \Fb} Pi_G^0 \qquad \text{for every } F \in \Fh ,
\]
and if $f \le 0$ a.e.\ the reverse inequality holds with $\max$ in place of $\min$. In
particular $f \ge 0$ and $g \ge 0$ imply $u_h \ge 0$ at every continuity point.
\end{theorem}

\begin{proof}
Let $u_\ast = \min_{F \in \Fh} u_h(q_F)$ and suppose it is attained at an interior
face $G$. Since $\mu = 0$ the system is $\A U = b$ and every row of $\A$ sums to zero
(Corollary~\ref{cor_monotone}), so
\[
  b_G = \sum_{F \ne G} \A_{GF}\, (U_F - u_\ast) \;\le\; 0 ,
\]
the sum running over all faces, since $\A_{GF} \le 0$ and $U_F \ge u_\ast$. With the
nonnegative weights $b_G = \int_\Omega f\,\chi_G \ge 0$, so $b_G = 0$ and every term of
the sum vanishes; hence $U_F = u_\ast$ at every face $F$ for which $\A_{GF} < 0$. By
Lemma~\ref{lem_nodes_dof} at most one face of each cell has zero margin, so every cell
has at least two faces of positive margin. By Theorem~\ref{thm_delaunay} the coupling of
a pair of faces of $T$ is strictly negative exactly when the margin of the \emph{third}
face of $T$ is positive, so at least two of the three pairs are strictly coupled and the
three faces of each cell are connected; adjacent cells share a face, so the strict
couplings connect all interior faces, and repeating the argument propagates the minimum
to a boundary face, where $u_\ast = \Pi_F^0 g$. The case
$f \le 0$ is the same argument applied to $-u_h$.
\end{proof}

\begin{lemma}[Bounds on cell averages, $\mu>0$]
\label{cor_cell}
Assume $\mu>0$ and the hypotheses of Theorem~\ref{thm_bounds}.
Let $[\alpha,\beta]$ denote $[a,b]$ in case (i) and
$[a-\delta,b+\delta]$ in case (ii).
Then the cell averages defined in~\eqref{eq_cellaverage} satisfy
\[
  \bar u_T\in[\alpha,\beta]
  \qquad\text{for every }T\in\Th.
\]
Moreover, every local midpoint value satisfies
\[
  u_T(m_F)\in[\alpha,\beta],
  \qquad T\in\Th,\quad F\subset\partial T.
\]
Neither conclusion requires $x_T\in Q_T$ or
$q_F\in\overline T$.
\end{lemma}

\begin{proof}
Write $U_F=u_h(q_F)$ and $w_{T,F}=u_T(m_F)$.
Theorem~\ref{thm_bounds} gives $U_F\in[\alpha,\beta]$.
On an unshifted face $F$, we have $q_F=m_F$ and $w_{T,F}=U_F$, so the midpoint
bound already holds.

Consider a shifted interior face $F$. Let $T_-$ be the
cell whose angle opposite $F$ is obtuse, and let $T_+$
be its neighbour. The minimal-offset rule gives
\[
  s_F^{T_-}=-s,\qquad s_F^{T_+}=s,\qquad s>0.
\]
Set $a_\pm=|T_\pm|/3$ and $w_\pm=w_{T_\pm,F}$.
Since $w_\pm$ is affine, and continuity at $q_F$ give
\[
  w_\pm
  =U_F\pm s|F|\nabla u_{T_\pm}\cdot n_F^{T_\pm}.
\]
Testing the scheme with $\varphi_F$ and using the exact
mass identity
$\int_T u_h\varphi_F=(|T|/3)w_{T,F}$ therefore yields
\begin{equation}
  (\kappa+\mu s a_+)w_+
  =(\kappa-\mu s a_-)w_-+s b_F.
  \label{eq_midpoint_face_relation}
\end{equation}
The mass sign condition~\eqref{eq_masssign} gives
$\kappa-\mu s a_-\ge0$, while the load estimates in the
proof of Theorem~\ref{thm_bounds} give
\[
  \frac{b_F}{\mu(a_-+a_+)}\in[\alpha,\beta].
\]
Thus~\eqref{eq_midpoint_face_relation} expresses $w_+$
as a convex combination of $w_-$ and this normalized
load, with strictly positive weight on the latter.

To control $w_-$, let $G_1,G_2$ be the other faces of
$T_-$ and set
\[
  c_j:=-(S_{T_-})_{FG_j}>0,\qquad j=1,2,
\]
where $S_{T_-}$ is the CR element stiffness matrix.
These coefficients are positive because the other two
angles of $T_-$ are acute. Expanding $u_{T_-}$ in the
local CR basis and using the zero row sums of $S_{T_-}$
gives
\begin{equation}
  w_-=
  \frac{U_F+s c_1w_{T_-,G_1}+s c_2w_{T_-,G_2}}
       {1+s(c_1+c_2)}.
  \label{eq_midpoint_obtuse_convex}
\end{equation}
This is a convex combination with strictly positive
weight on $U_F$.

Let $M$ be the maximum of all local midpoint values.
If $M>\beta$, it cannot occur on an unshifted face.
It cannot occur on the $T_+$ side of a shifted face,
because~\eqref{eq_midpoint_face_relation} combines a
value at most $M$ with a value at most $\beta<M$.
It cannot occur on the $T_-$ side either, by
\eqref{eq_midpoint_obtuse_convex} and $U_F\le\beta<M$.
Hence $M\le\beta$. The same argument at a global
minimum gives $w_{T,F}\ge\alpha$.

Finally, by~\eqref{eq_cellaverage},
$\bar u_T=\frac13\sum_{F\subset\partial T}w_{T,F}$,
so the cell average belongs to the same interval.
\end{proof}

\begin{corollary}[Bounds on cell averages, $\mu=0$]
\label{cor_cell_mu0}
Assume $\mu=0$ and the hypotheses of
Theorem~\ref{thm_bounds_mu0}. Set
\[
  \alpha=\min_{G\in\Fh^b}\Pi_G^0g,
  \qquad
  \beta=\max_{G\in\Fh^b}\Pi_G^0g.
\]
For every cell $T\in\Th$ and face $F\subset\partial T$:
\begin{enumerate}
\item[(i)] if $f\ge0$, then
  \[
    \bar u_T\ge\alpha,
    \qquad u_T(m_F)\ge\alpha;
  \]
\item[(ii)] if $f\le0$, then
  \[
    \bar u_T\le\beta,
    \qquad u_T(m_F)\le\beta.
  \]
\end{enumerate}
When $f=0$, both bounds hold.
No condition $x_T\in Q_T$ is required.
\end{corollary}

\begin{proof}
Use the notation of the preceding proof.
The identities~\eqref{eq_midpoint_face_relation}
and~\eqref{eq_midpoint_obtuse_convex} remain valid
when $\mu=0$, and the former becomes
\[
  w_+=w_-+\frac{s}{\kappa}b_F.
\]
If $f\ge0$, the nonnegative-weight load gives $b_F\ge0$,
and Theorem~\ref{thm_bounds_mu0} gives $U_F\ge\alpha$.

A global minimum of the local midpoint values below
$\alpha$ cannot occur on an unshifted face. If it
occurs on the $T_+$ side of a shifted face, then
$w_-\le w_+$, so the same minimum also occurs on the
$T_-$ side. But~\eqref{eq_midpoint_obtuse_convex}
excludes such a minimum, since it assigns strictly
positive weight to $U_F\ge\alpha$.
Thus every midpoint value, and hence its cell average,
is at least $\alpha$.

For $f\le0$, apply the same argument to $-u_h$.
Both bounds therefore hold when $f=0$.
\end{proof}

\begin{remark}
	Due to the affine nature of the approximation, the midpoint bounds also hold throughout the medial triangle $\operatorname{conv}\{m_F:F\subset\partial T\}$, which contains the cell centroid. They need not hold throughout $T$.  If pointwise bounds are required throughout each cell, a conservative bound-preserving limiter can be applied without changing the cell averages. For a comparison of DG slope limiters, see~\cite{frerichs2021reducing}.
\end{remark}

%% file: section_analysis.tex
\section{Error Analysis}
\label{sec_accuracy}

We investigate the accuracy of the PGCR method here. The associated DG method also inherits the same accuracy as the PGCR method, for any $\sigma_F>0$.

We compare $u_h$ with the standard CR solution $u_m$ for the same load and boundary
averages. The midpoint jumps of $u_h$ control the difference.

Throughout this section we assume (A), the minimal offsets of
Definition~\ref{def_minimal}, and $\mu \ge 0$. With $\theta_0$ as in
Section~\ref{sec_mesh}, set
\[
  C_\theta := \cot\theta_0, \qquad N_h := \max_{F\in\Fh}|\nu_F|, \qquad
  h := \max_{T\in\Th}\operatorname{diam}(T), \qquad \tau := h\sqrt{\mu/\kappa}.
\]
We assume that
\begin{equation}
  \tau \le 1, \qquad
  \tau N_h \sqrt{2C_\theta + 1/36} \le \tfrac12 .
  \label{eq_hcond}
\end{equation}
By~\eqref{eq_admissible}, $N_h \le C_\theta/2$. Thus~\eqref{eq_hcond} holds for
sufficiently small $h$ at fixed $\mu$ and $\kappa$, and for all $h$ when $\mu=0$.
Since $\theta_0 \le \pi/3$, \eqref{eq_hcond} implies $\tau N_h \le 1/2$. It follows that
$\mu |T|\,|s^T_F|/(3\kappa) \le \tau^2 N_h/6 \le 1/12$, so the mass sign
condition~\eqref{eq_masssign} holds and Corollaries~\ref{cor_monotone}
and~\ref{cor_stieltjes} give unique solvability.

Write $(\cdot,\cdot)$ and $\|\cdot\|$ for the $L^2(\Omega)$ inner product and norm.
For piecewise $H^1$ functions set
\[
  \mathcal B(w,v) := \kappa \sum_T \int_T \nabla w \cdot \nabla v + \mu(w,v),
  \qquad \|v\|_E^2 := \mathcal B(v,v) = \kappa |v|_h^2 + \mu\|v\|^2 .
\]
For $v\in\CRz$ write the load in~\eqref{eq_load} as
\[
  \ell_h(v) := \sum_{F\in\Fi} b_F v(m_F), \qquad
  b_F = (f,\varphi_F) + \iota (f,\chi_F-\varphi_F),
\]
where $\iota=0$ for the consistent load and $\iota=1$ for the nonnegative-weight load.
The CR solution $u_m\in\CRm$ and the PGCR solution $u_h\in\CRq$ of~\eqref{eq_PCR_1}
both take the values $\Pi_F^0g$ at boundary midpoints and satisfy
\[
  \mathcal B(u_m,v) = \mathcal B(u_h,v) = \ell_h(v) \qquad \forall\, v\in\CRz .
\]
The CR problem is uniquely solvable since $|\cdot|_h$ is a norm on $\CRz$.

\begin{lemma}[Comparison with the CR solution]
\label{lem_CR_comparison}
For $F\in\Fi$ let $J_F := \jump{u_h}(m_F)$, and set
\[
  z_J := \tfrac12 \sum_{F\in\Fi} J_F z_F \in \Zsp, \qquad w_m := u_h-z_J .
\]
Then $w_m-u_m\in\CRz$ and
\begin{equation}
  \|u_h-u_m\|_E^2 + \|w_m-u_m\|_E^2 = \|z_J\|_E^2 .
  \label{eq_CR_comparison}
\end{equation}
\end{lemma}

\begin{proof}
The functions $z_F$ of Section~\ref{sec_spaces} satisfy
$\jump{z_F}(m_G)=2\delta_{FG}$ on interior faces and vanish at boundary midpoints.
Thus $w_m$ has zero midpoint jumps and the same boundary midpoint values as $u_m$.
Subtracting the two equations and testing with $w_m-u_m$ gives
$\mathcal B(u_h-u_m,w_m-u_m)=0$. Expanding the square of
$z_J=(u_h-u_m)-(w_m-u_m)$ proves~\eqref{eq_CR_comparison}.
\end{proof}

\begin{lemma}[Control of the midpoint jumps]
\label{lem_midpoint_jumps}
Let $u\in H^2(\Omega)$ solve~\eqref{eq_model}, and set $e:=u-u_h$. Then
\begin{equation}
  J_F = -\nu_F\left(
    \frac{\mu}{\kappa}(e,\varphi_F) - (\Delta u,\varphi_F)
    + \frac{\iota}{\kappa}(f,\chi_F-\varphi_F)
  \right) \qquad (F\in\Fi).
  \label{eq_midpoint_jumps}
\end{equation}
Moreover,
\begin{equation}
  \|z_J\|_E \le h\sqrt{\kappa}\,N_h\sqrt{2C_\theta+\tau^2/36}
  \left(\|\Delta u\| + \frac{\mu}{\kappa}\|e\|
        + \frac{2\iota}{\kappa}\|f\|\right).
  \label{eq_jump_estimate}
\end{equation}
\end{lemma}

\begin{proof}
Testing~\eqref{eq_PCR_1} with $\varphi_F$ and using~\eqref{eq_CRbasis} gives
$\kappa |F|\jump{\partial_n u_h}=b_F-\mu(u_h,\varphi_F)$.
By continuity at $q_F$ and~\eqref{eq_jumpq},
$J_F=-\nu_F |F|\jump{\partial_n u_h}$. Substituting $f=\mu u-\kappa\Delta u$
gives~\eqref{eq_midpoint_jumps}.

The three-midpoint rule is exact for quadratics on each triangle, so the
$\varphi_F$ are mutually orthogonal in $L^2(\Omega)$. The $\chi_F$ are also
mutually orthogonal by the partition in~\eqref{eq_subtriangle}. In both cases
$\|\varphi_F\|^2=\|\chi_F\|^2=\mfm_F\le h^2/3$.
Applying Bessel's inequality separately to the two families in~\eqref{eq_midpoint_jumps}
gives
\[
  \|J\|_{\ell^2} \le \frac{N_h h}{\sqrt{3}}
  \left(\|\Delta u\| + \frac{\mu}{\kappa}\|e\|
        + \frac{2\iota}{\kappa}\|f\|\right).
\]
The local midpoint values of $z_J$ are $\pm J_F/2$ on interior faces and zero
on boundary faces. The same midpoint rule gives
$\|z_J\|^2=\tfrac14\sum_{F\in\Fi}\mfm_F J_F^2 \le (h^2/12)\|J\|_{\ell^2}^2$.
If $\alpha,\beta$ are the angles of $T$ at the endpoints of $F$, then
$|F|^2/|T|=2(\cot\alpha+\cot\beta)\le 4C_\theta$.
By~\eqref{eq_CRbasis} and Cauchy--Schwarz over the three faces of each cell,
\[
  |z_J|_h^2 \le \frac34\sum_T
  \sum_{\substack{F\subset\partial T\\ F\in\Fi}}
    \frac{|F|^2}{|T|} J_F^2
  \le 6 C_\theta \|J\|_{\ell^2}^2 .
\]
Combining the bounds for $\|J\|_{\ell^2}$, $\|z_J\|$ and $|z_J|_h$
gives~\eqref{eq_jump_estimate}.
\end{proof}

\begin{lemma}[The two load weights]
\label{lem_loadweights}
Let $f\in L^2(\Omega)$ and $v\in\CRz$, and write
\[
  \delta\ell_h(v)
  :=\sum_{F\in\Fh}
    \left(\int_\Omega f\,\chi_F-\int_\Omega f\,\varphi_F\right)
    v(m_F).
\]
Then
\[
  |\delta\ell_h(v)|
  \le Ch\|f\|_{L^2(\Omega)}|v|_h.
\]
If additionally $f\in H^1(\Omega)$, then
\[
  |\delta\ell_h(v)|
  \le Ch^2|f|_{H^1(\Omega)}|v|_h.
\]
In particular, for $f\in W^{1,\infty}(\Omega)$,
\[
  |\delta\ell_h(v)|
  \le Ch^2|f|_{W^{1,\infty}(\Omega)}
       |\Omega|^{1/2}|v|_h.
\]
The constant $C$ depends only on $\theta_0$.
\end{lemma}

\begin{proof}
Fix $T$ and set
\[
  \Lambda_T(f,v)
  :=\sum_{F\subset\partial T}
    \int_T f(\chi_F-\varphi_F)\,v(m_F).
\]
Since
$\sum_{F\subset\partial T}\chi_F
 =\sum_{F\subset\partial T}\varphi_F=1$,
subtracting $\bar v_T:=|T|^{-1}\int_T v$ gives
\[
  \Lambda_T(f,v)
  =\int_T f
    \sum_{F\subset\partial T}
    (\chi_F-\varphi_F)\bigl(v(m_F)-\bar v_T\bigr).
\]
The weights are uniformly bounded, and $v_T$ is affine, so
\[
  |\Lambda_T(f,v)|
  \le Ch_T\|f\|_{L^2(T)}
           \|\nabla v_T\|_{L^2(T)}.
\]
Summing over the cells and applying Cauchy--Schwarz
proves the first estimate.

If $f\in H^1(\Omega)$, the identities
$\int_T\chi_F=\int_T\varphi_F=|T|/3$
also allow us to replace $f$ by
$f-\bar f_T$, where $\bar f_T:=|T|^{-1}\int_T f$.
The Poincar\'e inequality therefore gives
\[
  |\Lambda_T(f,v)|
  \le Ch_T^2|f|_{H^1(T)}
            \|\nabla v_T\|_{L^2(T)}.
\]
Summation and Cauchy--Schwarz prove the second estimate.
The last follows from
$|f|_{H^1(\Omega)}
 \le|\Omega|^{1/2}|f|_{W^{1,\infty}(\Omega)}$.
\end{proof}


\begin{lemma}[CR interpolation and consistency]
\label{lem_interp}
For $u\in H^2(\Omega)$ let $I_m u\in\CRm$ be the face-average interpolant,
$(I_m u)(m_F)=\Pi_F^0u$ for all $F\in\Fh$. Then, for every $v\in\CRz$,
\begin{equation}
  \begin{aligned}
    \|u-I_m u\| + h\,|u-I_m u|_h
    &\le Ch^2 |u|_{H^2(\Omega)},\\
    \left|\sum_{F\in\Fh}\int_F (\nabla u\cdot n)\,\jump{v}\right|
    &\le Ch |u|_{H^2(\Omega)} |v|_h .
  \end{aligned}
  \label{eq_CR_interpolation}
\end{equation}
The constant $C$ depends only on $\theta_0$.
\end{lemma}

\begin{proof}
The local face-average interpolant is bounded on $H^1$ of the reference triangle
by the trace inequality and reproduces affine functions. Scaling and the
Bramble--Hilbert lemma give the first estimate.
For the CR consistency estimate \cite{CrouzeixRaviart1973},
\cite[(10.3.10)]{BrennerScott2008}, $\jump{v}$ has zero mean on every face,
including boundary faces. We may therefore subtract the face mean of
$\nabla u\cdot n$. On the patch $\omega_F$ of cells sharing $F$, the trace and
Poincar\'e inequalities bound the two $L^2(F)$ factors by
$C|F|^{1/2}|u|_{H^2(\omega_F)}$ and
$C|F|^{1/2}\bigl(\sum_{T\subset\omega_F}\|\nabla v\|_{L^2(T)}^2\bigr)^{1/2}$,
respectively. The second estimate follows by Cauchy--Schwarz and bounded
overlap of the patches.
\end{proof}

\subsection{Energy-norm error}

\begin{theorem}[Energy-norm error]
\label{thm_error}
Assume (A), the minimal offsets of Definition~\ref{def_minimal}, $\mu \ge 0$
with~\eqref{eq_hcond}, and $u \in H^2(\Omega)$.
Let $f\in L^2(\Omega)$, and let $u_h$ be the PGCR solution
with the consistent load or the nonnegative-weight load of~\eqref{eq_load}. Then
\[
  \sqrt{\kappa}\,|u-u_h|_h
  +\sqrt{\mu}\,\|u-u_h\|_{L^2(\Omega)}
  \le
  Ch\left(
    \sqrt{\kappa}\,|u|_{H^2(\Omega)}
    +\kappa^{-1/2}\|f\|_{L^2(\Omega)}
  \right),
\]
the last term being absent for the consistent load.
The constant $C$ depends only on $\theta_0$.
\end{theorem}

\begin{proof}
For $v\in\CRz$, integration by parts on each cell gives
\begin{equation}
  \begin{aligned}
    \mathcal B(u-u_m,v) &= R_2(v)+R_4(v),\\
    R_2(v) &= \kappa \sum_{F\in\Fh}\int_F (\nabla u\cdot n)\,\jump{v},
    \qquad R_4(v) = (f,v)-\ell_h(v).
  \end{aligned}
  \label{eq_err_eq}
\end{equation}
Set $S:=\sqrt{\kappa}\,|u|_{H^2(\Omega)}+\iota\,\kappa^{-1/2}\|f\|$.
Since $R_4(v)=-\iota\,\delta\ell_h(v)$, Lemmas~\ref{lem_loadweights}
and~\ref{lem_interp} give $|\mathcal B(u-u_m,v)|\le ChS\|v\|_E$.
By~\eqref{eq_CR_interpolation} and~\eqref{eq_hcond},
$\|I_m u-u\|_E \le Ch(1+\tau)\sqrt{\kappa}\,|u|_{H^2(\Omega)}\le ChS$.
The boundary midpoint values of $I_m u$ and $u_m$ agree, so we may take
$v=I_m u-u_m\in\CRz$. Then
\[
  \|v\|_E^2 = \mathcal B(I_m u-u,v)+\mathcal B(u-u_m,v) \le ChS\|v\|_E .
\]
The triangle inequality gives $\|u-u_m\|_E\le ChS$.

Now set $e=u-u_h$. By~\eqref{eq_CR_comparison} and~\eqref{eq_jump_estimate},
using $N_h\le C_\theta/2$ and~\eqref{eq_hcond},
\[
  \|e\|_E \le \|u-u_m\|_E + \|z_J\|_E
  \le ChS + \tau N_h\sqrt{2C_\theta+1/36}\,\sqrt{\mu}\,\|e\|
  \le ChS + \tfrac12\|e\|_E .
\]
Absorbing the last term and using
$\sqrt{\kappa}\,|e|_h+\sqrt{\mu}\,\|e\|\le\sqrt{2}\,\|e\|_E$ proves the result.
\end{proof}

\subsection{\texorpdfstring{$L^2$}{L2}-norm error}
To prove an $\mathcal{O}(h^2)$ error estimate in the $L^2$ norm, we additionally assume $f \in W^{1,\infty}(\Omega)$ and Hypothesis~(B) of Section~\ref{sec_displacement}. These are merely sufficient conditions.


\begin{theorem}[$L^2$-norm error]
\label{thm_error_L2}
Assume (A), the minimal offsets, $\mu \ge 0$ with~\eqref{eq_hcond}, $\Omega$ convex,
and hypothesis (B).
Let $u\in H^2(\Omega)$ and $f\in W^{1,\infty}(\Omega)$,
and let $u_h$ be the PGCR solution with the consistent load
or the nonnegative-weight load of~\eqref{eq_load}. Then
\[
  \|u-u_h\|_{L^2(\Omega)}
  \le
  Ch^2\left(
    \|u\|_{H^2(\Omega)}
    +\kappa^{-1}\|f\|_{W^{1,\infty}(\Omega)}
  \right),
\]
with $C$ depending only on $\theta_0$, $C_B$, $\Omega$, and
$\mu\operatorname{diam}(\Omega)^2/\kappa$.
\end{theorem}

\begin{proof}
Write $e := u - u_h$ and let $\psi \in H^1_0(\Omega)$ solve the dual problem
$\mu\psi - \kappa\Delta\psi = e$. Since $\Omega$ is convex,
\begin{equation}
  \|\psi\|_{H^2(\Omega)} \le C \kappa^{-1} \|e\|_{L^2(\Omega)}, \qquad
  \|\nabla\psi\|_{L^2(\Omega)} \le C_P \kappa^{-1} \|e\|_{L^2(\Omega)} ,
  \label{eq_dualreg}
\end{equation}
the second by testing the dual problem with $\psi$ and using the Poincar\'e inequality.
Let $I_m\psi \in \CRz$ be the Crouzeix--Raviart interpolant,
$(I_m\psi)(m_F) = |F|^{-1}\int_F \psi$, so that $\jump{I_m\psi}$ has zero mean on every
face and
$\|\psi - I_m\psi\|_{L^2(\Omega)} + h\,|\psi - I_m\psi|_h \le C h^2 |\psi|_{H^2(\Omega)}$.
Integrating by parts on each cell,
\begin{equation}
  \|e\|^2_{L^2(\Omega)}
  = \underbrace{\mu\!\int_\Omega\! e\,\psi + \kappa \sum_T \int_T \nabla e \cdot \nabla\psi}_{=:\, \mathrm{I}}
  \;-\; \underbrace{\kappa \sum_{F \in \Fh} \int_F \jump{e}\, (\nabla\psi \cdot n)}_{=:\, \mathrm{II}} .
  \label{eq_duality}
\end{equation}

\emph{Term \textrm{I}.} Put $v := I_m\psi$. Then
\[
  \mathrm{I} = \Bigl[ \mu\!\int_\Omega\! e\,v + \kappa\sum_T \int_T \nabla e \cdot \nabla v \Bigr]
  + \mu\!\int_\Omega\! e\,(\psi - v) + \kappa\sum_T \int_T \nabla e \cdot \nabla(\psi - v) .
\]
The last two terms are bounded by
$C\mu h^2 |\psi|_{H^2} \|e\|_{L^2} + C\kappa h |\psi|_{H^2} |e|_h$, which
by~\eqref{eq_dualreg} and Theorem~\ref{thm_error} is $O(h^2)\|e\|_{L^2}$. In the bracket,
$u_h$ contributes $\ell_h(v)$ by~\eqref{eq_PCR_1}, while $u$ contributes, by the identity
used in the proof of Theorem~\ref{thm_error},
$\int_\Omega f v + \kappa\sum_F \int_F (\nabla u\cdot n)\jump{v}$. Hence the bracket equals
$R_2(v) + R_4(v)$ in the notation of that proof. Since $\jump{v}$ has zero mean on every
face and $\jump{\psi} = 0$,
\[
  |R_2(v)| = \Bigl| \kappa \sum_F \int_F \bigl( \nabla u \cdot n - \overline{\nabla u \cdot n}^F \bigr)
  \jump{v - \psi} \Bigr|
  \le C \kappa\, h^{1/2} |u|_{H^2}\; h^{3/2} |\psi|_{H^2}
  \le C h^2 |u|_{H^2} \|e\|_{L^2} .
\]
For the consistent load, $R_4(v)=0$.
For the nonnegative-weight load,
Lemma~\ref{lem_loadweights} and~\eqref{eq_dualreg} give
\[
  |R_4(v)|
  \le Ch^2|f|_{W^{1,\infty}(\Omega)}
          |\Omega|^{1/2}|v|_h
  \le C\kappa^{-1}h^2
          |f|_{W^{1,\infty}(\Omega)}
          \|e\|_{L^2(\Omega)}.
\]

\emph{Term \textrm{II}.} On an interior face $F\in\Fh^i$,
$\jump{e}=-\jump{u_h}$ and
$\Pi_F^0\jump{e}=\nu_F|F|\jump{\partial_n u_h}$.
On a boundary face $F\in\Fh^b$, we instead have
$\jump{e}=g-u_h$, whose face average vanishes because
$\Pi_F^0u_h=u_h(m_F)=\Pi_F^0g$.
Splitting each jump into its face average and its zero-mean
part therefore gives
\[
  -\mathrm{II}
  = -\kappa\sum_{F\in\Fh}\int_F
  \bigl(\jump{e}-\Pi_F^0\jump{e}\bigr)
  \bigl(\nabla\psi\cdot n
        -\overline{\nabla\psi\cdot n}^F\bigr)
  \;-\;\sum_{F\in\Fh^i}
  \bigl(d_F\cdot\overline{\nabla\psi}^F\bigr)
  \,\kappa|F|\jump{\partial_n u_h},
\]
where the second sum uses $d_F=\nu_F|F|n$ with $n$ constant
on $F$. By the trace and Poincar\'e inequalities, the absolute
value of the first term is bounded by
$C\kappa h\,|e|_h\,|\psi|_{H^2}
=O(h^2)\|e\|_{L^2}$
by Theorem~\ref{thm_error} and~\eqref{eq_dualreg}.

\emph{The scheme row.}
For $G\in\Fh^i$, testing~\eqref{eq_PCR_1} with $\varphi_G$
and using
$\nabla\varphi_G|_T=\tfrac{|G|}{|T|}n_G^T$
gives
\begin{equation}
  \kappa|G|\,\jump{\partial_n u_h}
  =b_G-\mu\int_\Omega u_h\varphi_G
  =\mu\int_\Omega e\,\varphi_G
   -\kappa\int_\Omega\Delta u\,\varphi_G,
  \label{eq_fluxrow}
\end{equation}
for the consistent load, using $f=\mu u-\kappa\Delta u$.
For the nonnegative-weight load, the rightmost expression
has the additional term
\[
  \delta b_G:=\int_\Omega f(\chi_G-\varphi_G).
\]
We first treat the consistent load.

Set
$\Lambda_F:=\mfm_F^{-1}\int_\Omega\Delta u\,\varphi_F$.
The second sum in Term~\textrm{II} becomes
\begin{equation}
  \kappa\sum_{F\in\Fh}
    \mfm_F\Lambda_F
    \bigl(d_F\cdot\overline{\nabla\psi}^F\bigr)
  -\mu\sum_{F\in\Fh}
    \bigl(d_F\cdot\overline{\nabla\psi}^F\bigr)
    \int_\Omega e\,\varphi_F,
  \label{eq_twosums}
\end{equation}
where the boundary-face contributions vanish because $d_F=0$.

The trace inequality gives
\[
  \sum_{F\in\Fh}
    |\overline{\nabla\psi}^F|^2
  \le C\left(
    h^{-2}\|\nabla\psi\|_{L^2(\Omega)}^2
    +|\psi|_{H^2(\Omega)}^2
  \right).
\]
Together with $|d_F|\le Ch$,
$|\int_\Omega e\,\varphi_F|
 \le Ch\|e\|_{L^2(\omega_F)}$,
and bounded overlap of the face patches, this bounds
the absolute value of the second sum in~\eqref{eq_twosums} by
\[
  C\mu h
  \left(\|\nabla\psi\|_{L^2(\Omega)}
        +h|\psi|_{H^2(\Omega)}\right)
  \|e\|_{L^2(\Omega)}.
\]
For $\mu>0$, Theorem~\ref{thm_error} and~\eqref{eq_dualreg}
make this $O(h^2)\|e\|_{L^2(\Omega)}$.
For $\mu=0$, the sum vanishes.

\emph{Where \textup{(B)} enters.}
In two dimensions,
$H^2(\Omega)\hookrightarrow W^{1,4}(\Omega)$.
The identity $\kappa\Delta u=\mu u-f$ therefore gives
\[
  \kappa\|\Delta u\|_{W^{1,4}(\Omega)}
  \le C\left(
    \mu\|u\|_{H^2(\Omega)}
    +\|f\|_{W^{1,\infty}(\Omega)}
  \right).
\]
Moreover,
$W^{1,4}(\Omega)\hookrightarrow L^\infty(\Omega)$
and $H^1(\Omega)\hookrightarrow L^4(\Omega)$ imply
\[
  \|(\Delta u)\nabla\psi\|_{H^1(\Omega)}
  \le
  C\|\Delta u\|_{W^{1,4}(\Omega)}
   \|\psi\|_{H^2(\Omega)}.
\]

By~\eqref{eq_dfield}, the first sum in~\eqref{eq_twosums}
equals $\kappa\int_\Omega\dfield\cdot w_h$, where
\[
  w_h|_{K_{T,F}}
  :=\Lambda_F\,\overline{\nabla\psi}^F.
\]
Set $w:=(\Delta u)\nabla\psi$.
Hypothesis~(B) gives
\[
  \kappa\left|\int_\Omega\dfield\cdot w\right|
  \le
  C\kappa C_Bh^2
  \|\Delta u\|_{W^{1,4}(\Omega)}
  \|\psi\|_{H^2(\Omega)}.
\]

To estimate $w_h-w$, define the piecewise constant fields
\[
  \Lambda_h|_{K_{T,F}}:=\Lambda_F,
  \qquad
  \mathbf p_h|_{K_{T,F}}
  :=\overline{\nabla\psi}^F,
\]
so that $w_h=\Lambda_h\mathbf p_h$.
The averages defining $\Lambda_F$ reproduce constants.
Local Poincar\'e and trace inequalities, followed by
summation over the face patches, give
\[
  \|\Lambda_h-\Delta u\|_{L^4(\Omega)}
  \le Ch|\Delta u|_{W^{1,4}(\Omega)},
  \qquad
  \|\mathbf p_h\|_{L^4(\Omega)}
  \le C\|\psi\|_{H^2(\Omega)},
\]
and
\[
  \|\mathbf p_h-\nabla\psi\|_{L^2(\Omega)}
  \le Ch|\psi|_{H^2(\Omega)}.
\]
Consequently, H\"older's inequality yields
\[
\begin{aligned}
  \|w_h-w\|_{L^2(\Omega)}
  &\le
    \|\Lambda_h-\Delta u\|_{L^4(\Omega)}
    \|\mathbf p_h\|_{L^4(\Omega)}
    +\|\Delta u\|_{L^\infty(\Omega)}
     \|\mathbf p_h-\nabla\psi\|_{L^2(\Omega)}
  \\
  &\le
    Ch\|\Delta u\|_{W^{1,4}(\Omega)}
       \|\psi\|_{H^2(\Omega)}.
\end{aligned}
\]
Using~\eqref{eq_dL2},
\[
  \kappa\left|
    \int_\Omega\dfield\cdot(w_h-w)
  \right|
  \le
  C\kappa h^2
  \|\Delta u\|_{W^{1,4}(\Omega)}
  \|\psi\|_{H^2(\Omega)}.
\]
Thus, by~\eqref{eq_dualreg}, the first sum
in~\eqref{eq_twosums} is bounded in absolute value by
\[
  Ch^2\kappa^{-1}
  \left(
    \mu\|u\|_{H^2(\Omega)}
    +\|f\|_{W^{1,\infty}(\Omega)}
  \right)
  \|e\|_{L^2(\Omega)}.
\]

\emph{The nonnegative-weight load.}
The additional contribution from $\delta b_F$ in the
scheme row is
\[
  -\sum_{F\in\Fh^i}
    \delta b_F\,
    \bigl(d_F\cdot\overline{\nabla\psi}^F\bigr)
  =-\delta\ell_h(z_h),
\]
where $z_h\in\CRz$ is defined by
\[
  z_h(m_F)=d_F\cdot\overline{\nabla\psi}^F.
\]
Its boundary values vanish because $d_F=0$ there.
An inverse estimate and the face-average bound above give
\[
  |z_h|_h^2
  \le C\sum_{F\in\Fh}|z_h(m_F)|^2
  \le C\left(
    \|\nabla\psi\|_{L^2(\Omega)}^2
    +h^2|\psi|_{H^2(\Omega)}^2
  \right).
\]
Lemma~\ref{lem_loadweights} and~\eqref{eq_dualreg}
therefore imply
\[
  |\delta\ell_h(z_h)|
  \le
  Ch^2|f|_{W^{1,\infty}(\Omega)}
       |\Omega|^{1/2}|z_h|_h
  \le
  C\kappa^{-1}h^2
       |f|_{W^{1,\infty}(\Omega)}
       \|e\|_{L^2(\Omega)}.
\]

Collecting the contributions in~\eqref{eq_duality}
and using Theorem~\ref{thm_error} gives
\[
  \|e\|_{L^2(\Omega)}^2
  \le
  Ch^2\left(
    \|u\|_{H^2(\Omega)}
    +\kappa^{-1}\|f\|_{W^{1,\infty}(\Omega)}
  \right)
  \|e\|_{L^2(\Omega)},
\]
with the stated dependence of $C$ on
$\mu\operatorname{diam}(\Omega)^2/\kappa$.
If $e\ne0$, division by $\|e\|_{L^2(\Omega)}$
proves the result; otherwise it is immediate.
\end{proof}


\begin{remark}[The harmonic case]
\label{rem_harmonic}
If $\mu = 0$ and $f \equiv 0$, then $b_G = 0$ and~\eqref{eq_fluxrow} gives
$\jump{\partial_n u_h} = 0$ on every interior face; by~\eqref{eq_jumpq},
$\jump{u_h}(m_F) = 0$, so $u_h \in \CRm$, and since $q_F = m_F$ on boundary faces,
$u_h$ is exactly the Crouzeix--Raviart solution. In this case $\dfield$ plays no role and the
classical $O(h^2)$ estimate holds under the usual primal and dual regularity
assumptions, without the displacement condition (B).
\end{remark}

%% file: numerics/convergence_experiment/convergence_experiment.tex
\subsection{Accuracy on unstructured Delaunay meshes}
\label{sec_numerics_conv}
This experiment verifies the accuracy of the PGCR scheme. The domain $\Omega$ is set as the unit square, $\mu=\kappa=1$, and a manufactured solution of the follow form is selected:  
\[
 u=\sin(\pi x)\sin(\pi y)+0.2\sin(2\pi x)\sin(3\pi y),
\]
so $f=(1+2\pi^2)\sin(\pi x)\sin(\pi y)+0.2(1+13\pi^2)\sin(2\pi x)\sin(3\pi y)$.
We compare CR with the consistent load and PGCR with the consistent and nonnegative-weight loads. PGCR uses the minimal offsets with $\gamma_0=0.3$.
 
\subsubsection{Mesh families numerically consistent with hypothesis (B)} 
	A sequence of unstructured Delaunay triangulations is considered.. Various information about the meshes is provided in Table~\ref{tab_conv2}. We note in particular that the meshes have shifted faces (PGCR does not reduce to CR), and that hypothesis~(B) is not enforced. 
 
The errors are evaluated on the actual cellwise affine trial solution:
\[
 E_0=\|u-u_h\|_{L^2(\Omega)},\qquad
 E_1=\Bigl(\sum_T\|\nabla u-\nabla u_h\|_{L^2(T)}^2\Bigr)^{1/2},\qquad
 E_E=(\kappa E_1^2+\mu E_0^2)^{1/2}.
\] 

The load variants give different PGCR solutions for this smooth, nonconstant source.   All three schemes exhibit approximately second-order convergence in the
$L^2$ norm and first-order convergence in the broken $H^1$ seminorm and
the energy norm on these mesh families. 

\begin{center}
\small
\setlength{\tabcolsep}{5pt}
\begin{tabular}{@{}rlrrrrr@{}}
\toprule
 $|\mathcal{T}_h|$ & Scheme & $E_0$ & rate ($E_0$) & $E_1$ & $E_E$ & rate ($E_E$)\\
\midrule
  264 & CR & $9.504\times10^{-3}$ & -- & $4.244\times10^{-1}$ & $4.245\times10^{-1}$ & --\\
      & PGCR: consistent & $9.782\times10^{-3}$ & -- & $4.259\times10^{-1}$ & $4.260\times10^{-1}$ & --\\
      & PGCR: nonnegative & $9.325\times10^{-3}$ & -- & $4.262\times10^{-1}$ & $4.263\times10^{-1}$ & --\\
\addlinespace
  1108 & CR & $2.327\times10^{-3}$ & 2.11 & $2.103\times10^{-1}$ & $2.103\times10^{-1}$ & 1.05\\
   & PGCR: consistent & $2.431\times10^{-3}$ & 2.09 & $2.111\times10^{-1}$ & $2.111\times10^{-1}$ & 1.05\\
   & PGCR: nonnegative & $2.304\times10^{-3}$ & 2.10 & $2.111\times10^{-1}$ & $2.111\times10^{-1}$ & 1.05\\
\addlinespace
  4366 & CR & $6.026\times10^{-4}$ & 2.05 & $1.060\times10^{-1}$ & $1.061\times10^{-1}$ & 1.04\\
   & PGCR: consistent & $6.065\times10^{-4}$ & 2.11 & $1.063\times10^{-1}$ & $1.063\times10^{-1}$ & 1.04\\
   & PGCR: nonnegative & $5.866\times10^{-4}$ & 2.07 & $1.064\times10^{-1}$ & $1.064\times10^{-1}$ & 1.04\\
\addlinespace
  17406 & CR & $1.532\times10^{-4}$ & 2.26 & $5.317\times10^{-2}$ & $5.317\times10^{-2}$ & 1.14\\
   & PGCR: consistent & $1.569\times10^{-4}$ & 2.23 & $5.334\times10^{-2}$ & $5.334\times10^{-2}$ & 1.14\\
   & PGCR: nonnegative & $1.496\times10^{-4}$ & 2.26 & $5.334\times10^{-2}$ & $5.334\times10^{-2}$ & 1.14\\
\addlinespace
  69254 & CR & $3.847\times10^{-5}$ & 2.09 & $2.667\times10^{-2}$ & $2.667\times10^{-2}$ & 1.04\\
   & PGCR: consistent & $4.094\times10^{-5}$ & 2.03 & $2.675\times10^{-2}$ & $2.675\times10^{-2}$ & 1.04\\
   & PGCR: nonnegative & $3.824\times10^{-5}$ & 2.06 & $2.675\times10^{-2}$ & $2.675\times10^{-2}$ & 1.04\\
\bottomrule
\end{tabular}
\captionof{table}{Errors and rates of convergence for the manufactured solution from Section~\ref{sec_numerics_conv}.}
\end{center}
\begin{center}
\small
\begin{tabular}{@{}rrrrr@{}}
\toprule
 $h$ & $\theta_{\min}$ & $\theta_{\max}$ & Shifted faces  \\
\midrule
 0.168371 & $17.82^\circ$ & $128.08^\circ$ & 76  \\
 0.086414 & $17.93^\circ$ & $139.17^\circ$ & 276  \\
 0.044690 & $16.54^\circ$ & $135.79^\circ$ & 1075  \\
 0.024387 & $13.76^\circ$ & $142.78^\circ$ & 4159  \\
 0.012592 & $14.11^\circ$ & $140.77^\circ$ & 16947  \\
\bottomrule
\end{tabular}
\captionof{table}{Mesh sizes and diagnostics from Section~\ref{sec_numerics_conv}.}
\label{tab_conv2}
\end{center}

\subsubsection{A mesh family that violates hypothesis (B)} 
Here we illustrate that the PGCR scheme can lose second order accuracy in the $L^2$-norm on certain Delaunay triangulations. The domain $\Omega=(0,1)^2$ is divide into $n^2$ equal squares. In each square, add the
midpoints of its bottom and top edges and the point with local coordinates
$P=(2/5,1/5)$. Join $P$ to all six boundary vertices. Repeat the same tile
without rotations or reflections. This gives $6n^2$ triangles and maximum
cell diameter $h=1/n$.

\begin{figure}[htb!]
\includegraphics[width=.96\textwidth]{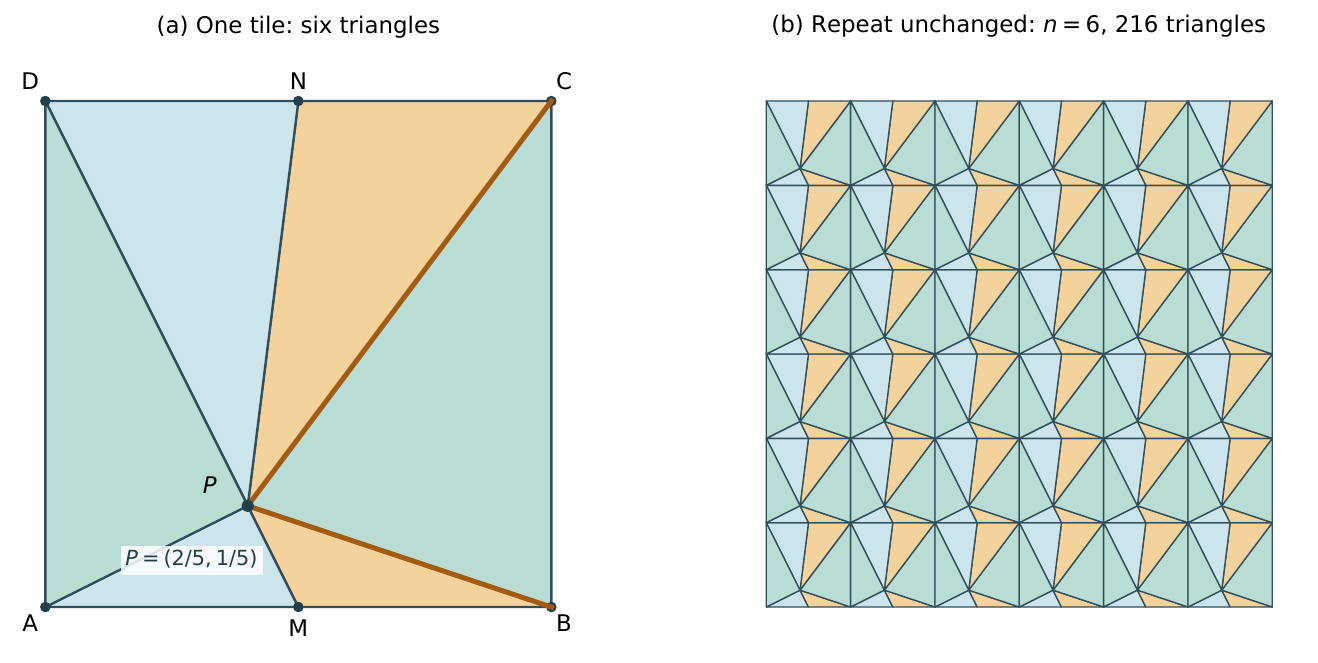}
\end{figure}
\textbf{Mesh conditions.}
The angles range from $18.435^\circ$ to $116.565^\circ$.
Every interior face satisfies
$\cot\phi_F^T+\cot\phi_F^{T'}\ge 5/24$; every boundary opposite angle is
nonobtuse. Thus the family is uniformly shape regular and strictly Delaunay,
and satisfies the boundary angle condition. No boundary modification is needed.

\textbf{Exact failure of (B).}
Use the minimal offsets with $\gamma_0 = 0.3$. On the unit tile, only $BP$ and
$CP$ are shifted. The displacement is directed from the triangle with an
obtuse opposite angle into its neighbor. The relevant exact values are
\begin{center}
\begin{tabular}{ccccc}
\toprule
Face & Opposite cotangents & Offset factor $\nu_F$ & $d_F$ & $\int\chi_F$\\
\midrule
$BP$ & $-1/2,\ 4/3$ & $3/8$ & $(3/40,9/40)$ & $7/60$\\
$CP$ & $-1/8,\ 1/3$ & $3/32$ & $(3/40,-9/160)$ & $1/6$\\
\bottomrule
\end{tabular}
\end{center}
Here $d_F=\nu_F |F|n_F$, and $\int\chi_F$ is one third of the combined
area of the two adjacent triangles. Consequently, the integral of
$\mathbf d$ over one unit tile is
\[
 \frac7{60}\left(\frac3{40},\frac9{40}\right)
 +\frac16\left(\frac3{40},-\frac9{160}\right)
 =\frac1{1600}(34,27).
\]
Scaling by $h$ and summing over $n^2$ tiles gives
\[
 \int_\Omega\mathbf d_h=\frac h{1600}(34,27).
\]
Testing the full $H^1(\Omega)^2$ dual norm with the constant unit vector
$(34,27)/\sqrt{1885}$ therefore yields
\[
 \|\mathbf d_h\|_*\ge\frac{\sqrt{1885}}{1600}h,
 \qquad
 \frac{\|\mathbf d_h\|_*}{h^2}
 \ge\frac{\sqrt{1885}}{1600}n\longrightarrow\infty.
\]
Thus (B) fails despite the uniform lower bound of $5/24$ on the interior cotangent sums.
 
Only the mesh changes, everything else is the same as in the earlier unstructured-mesh convergence study.
\begin{figure}[htb!] 
\includegraphics[width=.98\textwidth]{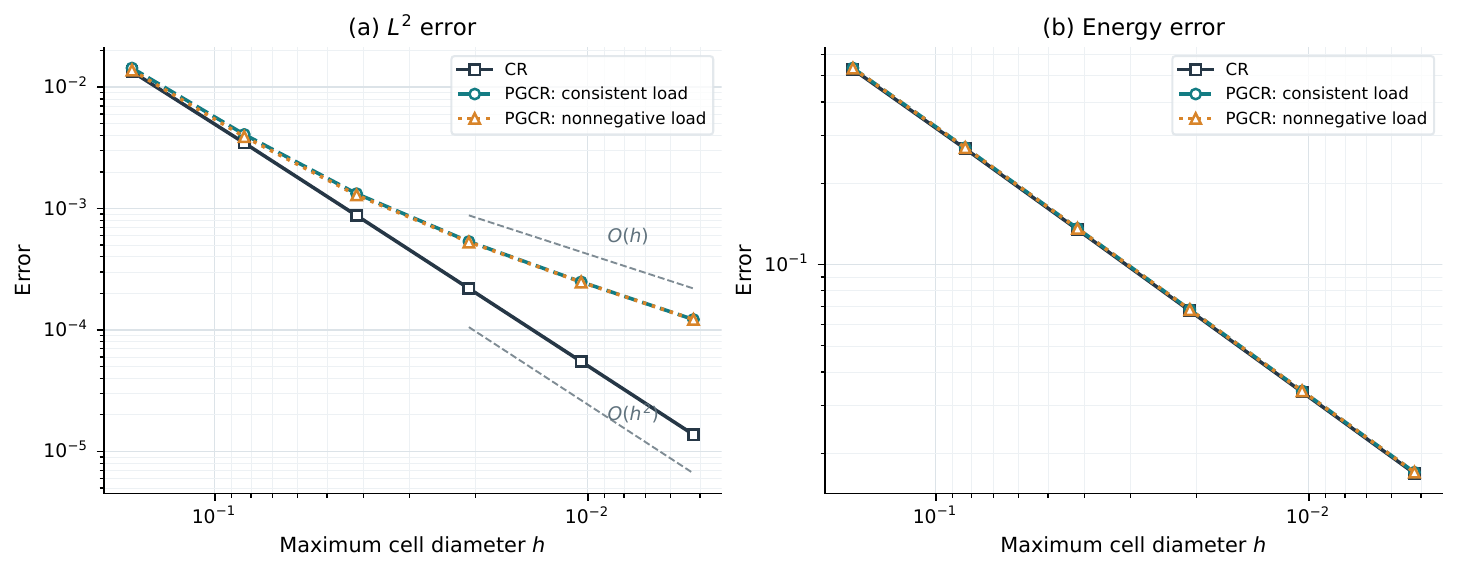}
\end{figure}

\begin{table}[htb!]
\centering
\small
\begin{tabular}{rr r r r r r r}
\toprule
& & \multicolumn{2}{c}{CR} & \multicolumn{2}{c}{PGCR, consistent} & \multicolumn{2}{c}{PGCR, nonnegative}\\
$n$ & $|\mathcal{T}_h|$ & $L^2$ error & Rate & $L^2$ error & Rate & $L^2$ error & Rate\\
\midrule
6 & 216 & 1.3428e-02 & -- & 1.4364e-02 & -- & 1.3787e-02 & --\\
12 & 864 & 3.4683e-03 & 1.953 & 4.0770e-03 & 1.817 & 3.9094e-03 & 1.818\\
24 & 3,456 & 8.7573e-04 & 1.986 & 1.3267e-03 & 1.620 & 1.2918e-03 & 1.598\\
48 & 13,824 & 2.1960e-04 & 1.996 & 5.3520e-04 & 1.310 & 5.2955e-04 & 1.286\\
96 & 55,296 & 5.4957e-05 & 1.999 & 2.4892e-04 & 1.104 & 2.4811e-04 & 1.094\\
192 & 221,184 & 1.3745e-05 & 1.999 & 1.2202e-04 & 1.029 & 1.2190e-04 & 1.025\\
\bottomrule
\end{tabular}
\caption{$L^2$ errors and successive rates, computed using the actual maximum diameter $h_n$.}
\label{tab_conv_Dmesh_1}
\end{table}
\begin{table}[ht]
\centering
\begin{tabular}{lrrrr}
\toprule
Scheme & Broken-$H^1$ error & Rate & Energy error & Rate\\
\midrule
CR                & 1.6869e-02 & 1.000 & 1.6869e-02 & 1.000\\
PGCR, consistent  & 1.7031e-02 & 1.000 & 1.7031e-02 & 1.000\\
PGCR, nonnegative & 1.7031e-02 & 1.000 & 1.7031e-02 & 1.000\\
\bottomrule
\end{tabular}
\caption{Broken-$H^1$ and energy errors at $n=192$, with rates from the preceding level.}
\label{tab_conv_Dmesh_2}
\end{table} 
As can be seen in Tables~\ref{tab_conv_Dmesh_1} and~\ref{tab_conv_Dmesh_2},
CR retains second-order $L^2$ convergence, whereas both PGCR variants approach first order on this mesh family. All three schemes retain first-order broken-$H^1$ and energy convergence.

The obtuse triangles produce positive off-diagonal entries in the CR stiffness matrix, so the usual M-matrix argument for bound preservation does not apply. The family satisfies (A) and the mass sign condition~\eqref{eq_masssign} at every level. Consequently, despite the deterioration in the $L^2$ convergence rate, PGCR with the nonnegative-weight load retains the bounds of Theorem~\ref{thm_bounds}(i), while PGCR with the consistent load satisfies the relaxed bounds of Theorem~\ref{thm_bounds}(ii).

%% file: numerics/two_squares_experiment/two_squares_experiment.tex
\providecommand{\BPfigdir}{.}

\subsection{Simultaneous lower and upper bound violations}
\label{sec:num_both_bounds}
\begin{figure}[htbp]
  \centering
  \includegraphics[width=0.30\textwidth]{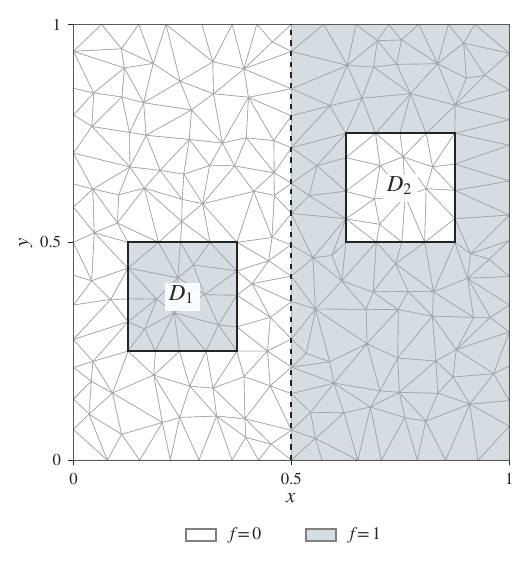}
  \caption{Source distribution and fitted Delaunay mesh. The shaded region
    has $f=1$; the white region has $f=0$. The dashed line marks $x=1/2$.}
  \label{fig:num_both_bounds_mesh}
\end{figure}

In the model problem~\eqref{eq_model}, we set $\kappa=3\times10^{-4}$,
$\mu=1$, $\Omega=(0,1)^2$, and $u=0$ on $\partial\Omega$.
Let $R=[1/2,1]\times[0,1]$, $D_1=[1/8,3/8]\times[1/4,1/2]$, and
$D_2=[5/8,7/8]\times[1/2,3/4]$. The source term is piecewise constant
(Fig.~\ref{fig:num_both_bounds_mesh}):
\[
  f=\mathbf{1}_{D_1}+\mathbf{1}_{R\setminus D_2}.
\]
Since $0\le f\le1$, the exact solution satisfies $0\le u\le1$.

We use an unstructured Delaunay mesh fitted to all source interfaces, so
$f$ is constant on each triangle. The mesh was selected to exhibit both
lower and upper CR violations. For PGCR, the minimal-offset rule uses
$\gamma_0=0.3$ and shifts 98 interior faces. The mesh diagnostics are
listed in Table~\ref{tab:num_both_bounds_mesh}. In particular, the mesh
contains obtuse triangles and the mass sign condition~\eqref{eq_masssign}
is satisfied; $m_{\min}$ denotes the minimum factor in that condition.

\begin{table}[htb!]
  \centering
  \caption{Mesh and offset diagnostics for the bound-violation experiment.
    $N_T$ and $N_F^i$ count cells and interior faces;
    $N_{\mathrm{shift}}$ counts shifted faces.}
  \label{tab:num_both_bounds_mesh}
  \small
  \begin{tabular}{@{}rrrrrr@{}}
    \toprule
    $N_T$ & $N_F^i$ & $\theta_{\min}$ & $\theta_{\max}$
      & $N_{\mathrm{shift}}$ & $m_{\min}$ \\
    \midrule
    390 & 557 & $18.00^{\circ}$ & $133.37^{\circ}$ & 98 & 0.3769 \\
    \bottomrule
  \end{tabular}
\end{table}

\begin{figure}[htb!]
  \centering
  \includegraphics[width=\linewidth]{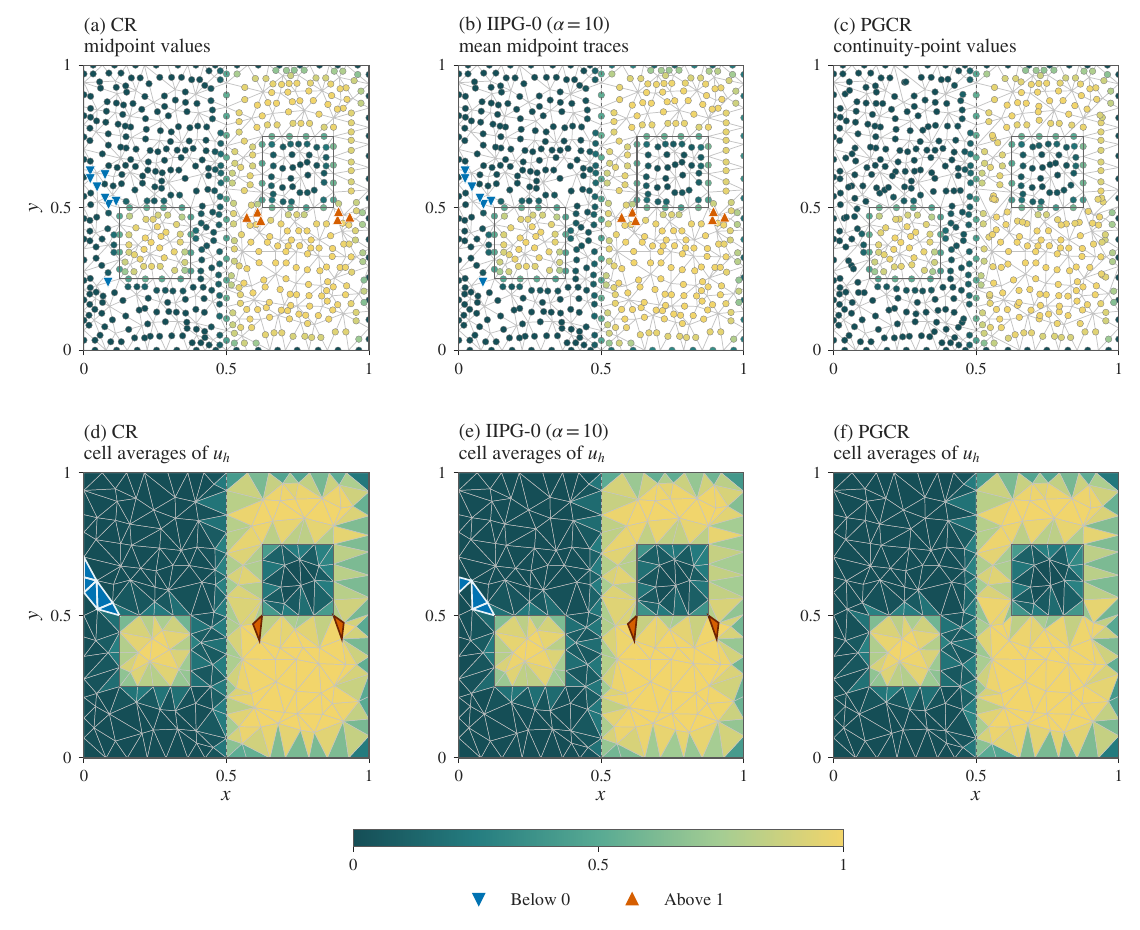}
  \caption{CR (left), IIPG-0 (centre), and PGCR (right).
    Top: CR midpoint values, averaged IIPG-0 midpoint traces, and PGCR
    continuity-point values. Bottom: cell averages of $u_h$.
    Blue and orange indicate values below zero and above one, respectively;
    values in $[0,1]$ use the common teal-to-gold scale.}
  \label{fig:num_both_bounds_comparison}
\end{figure}

We compare CR, PGCR, and the classical weakly penalized IIPG-0 method,
using exact mass and load integration throughout. IIPG-0 penalizes
face-average jumps with $\sigma_F=10\kappa/|F|$ and imposes the Dirichlet
condition weakly; its mass and load terms use the full DG test function.
On this fitted mesh, the two PGCR loads from~\eqref{eq_load} agree, so
their solutions coincide.

For CR and PGCR, we record the face values $u_h(q_F)$, and the cell
averages $|T|^{-1}\int_Tu_h = u_T(x_T)$, where $x_T$ is the cell centroid. 
For IIPG-0, we record $\{u_h\}(m_F)$, the average of the two midpoint
traces on an interior face (the one-sided trace on a boundary face), and
the cell average of the full DG solution.
Table~\ref{tab:num_both_bounds_extrema} reports the global extrema.

\begin{table}[htb!]
  \centering
  \caption{Global extrema for the simultaneous bound-violation experiment.
    Both PGCR loads give the same values.}
  \label{tab:num_both_bounds_extrema}
  \small
  \setlength{\tabcolsep}{5pt}
  \renewcommand{\arraystretch}{1.15}
  \begin{tabular}{@{}llrr@{}}
    \toprule
    Scheme & Quantity & Minimum & Maximum \\
    \midrule
    CR & $u_h(m_F)$ & $-0.033989$ & $1.049321$ \\
       & $|T|^{-1}\int_Tu_h$ & $-0.015821$ & $1.015528$ \\
    \addlinespace
    IIPG-0 & $\{u_h\}(m_F)$ & $-0.026575$ & $1.042901$ \\
       & $|T|^{-1}\int_Tu_h$ & $-0.012303$ & $1.013167$ \\
    \addlinespace
    PGCR, both loads & $u_h(q_F)$ & $0$ & $0.999985$ \\
       & $|T|^{-1}\int_Tu_h$ & $1.40629\times10^{-11}$ & $0.999978$ \\
    \bottomrule
  \end{tabular}
\end{table}

CR exhibits both lower and upper violations in the same solution
(Fig.~\ref{fig:num_both_bounds_comparison}). The face undershoot and
overshoot are $3.40\times10^{-2}$ and $4.93\times10^{-2}$, respectively;
the corresponding cell-average deviations are $1.58\times10^{-2}$ and
$1.55\times10^{-2}$. IIPG-0 also violates both bounds: its face-average
undershoot and overshoot are $2.66\times10^{-2}$ and $4.29\times10^{-2}$,
and its cell-average deviations are $1.23\times10^{-2}$ and
$1.32\times10^{-2}$. Both violations persist for every tested penalty
$\sigma_F=\alpha\kappa/|F|$, with
$\alpha\in\{1,2,5,10,20,50,100\}$.

	In accordance with Theorem~\ref{thm_bounds}, the PGCR computations satisfy
$u_h(q_F)\in[0,1]$ .  Lemma~\ref{cor_cell} also guarantees that the cell averages of $u_h$ remain in $[0,1]$; Table~\ref{tab:num_both_bounds_extrema} confirms this is holds for the experiment.
 
\begin{figure}[htb!]
  \centering
  \includegraphics[width=\linewidth]{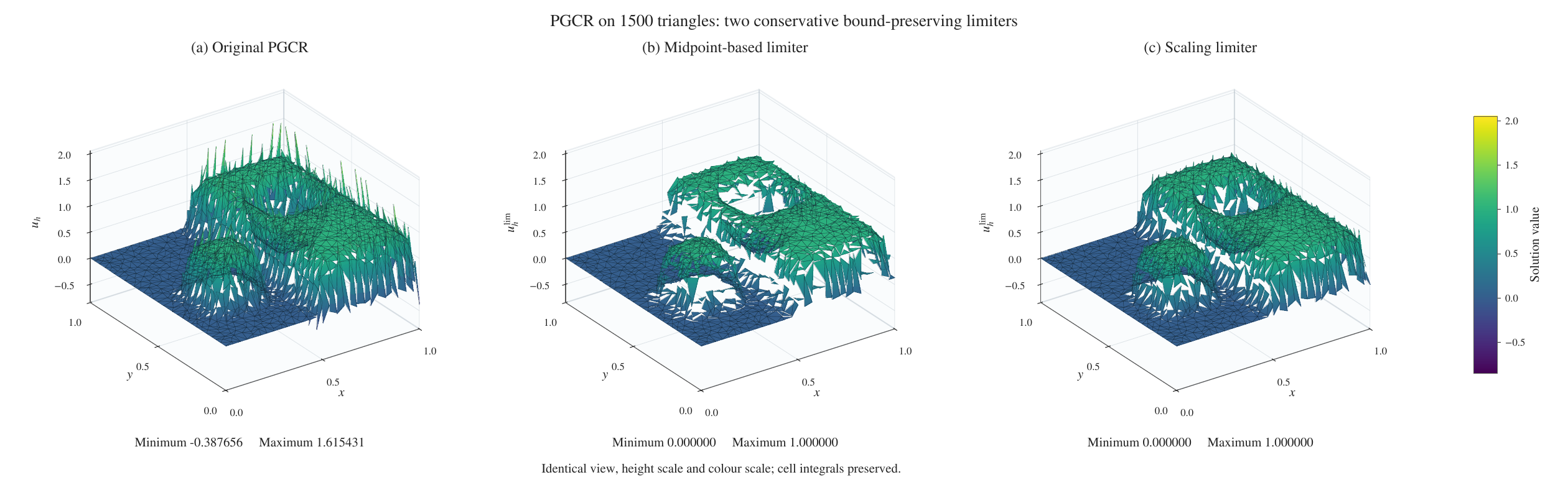}
  \caption{Full PGCR solution. (a) original solution without limiter, (b) midpoint limiter, (c) scaling limiter.  Both limiters are described in~\cite{frerichs2021reducing}.
  }
  \label{fig:num_both_bounds_comparison2}
\end{figure}

Fig.~\ref{fig:num_both_bounds_comparison2} shows the full PGCR
solution, which need not satisfy the bounds pointwise, even though
its values at the continuity points and its cell averages do.
These bounded cell averages allow a conservative bound-preserving
limiter to enforce the bounds throughout every cell while
preserving each cell integral.

%% file: section_appendix.tex
\section{SIPG-0 bounds on non-obtuse meshes} 
\label{app_sipg} 
The conclusions of Appendix~\ref{app_sipg} hold in any dimension on simplicial meshes. To keep the presentation clean, assume $\mu = 0$ and homogeneous Dirichlet data $g = 0$.
The SIPG-0 method seeks $u_h \in \VDG$ with $a^{\mathrm S}_h(u_h, v_h) = \ell_h(v_h)$ for all
$v_h \in \VDG$, where
\begin{align*}
a^{\mathrm S}_h(u_h,v_h)
 &= \sum_T \int_T \kappa \nabla u_h \cdot \nabla v_h
  - \sum_{F \in \Fh} \int_F \kappa \avg{\nabla u_h \cdot n}\, \jump{v_h}
  - \sum_{F \in \Fh} \int_F \kappa \avg{\nabla v_h \cdot n}\, \jump{u_h}
  \\
  &+ \sum_{F \in \Fh} \int_F \sigma_F\, \Pi_F^0\jump{u_h}\; \Pi_F^0\jump{v_h},
\\
\ell_h(v_h) &= \sum_T |T|\, f(x_T)\, v_h(x_T),
\end{align*}
with $x_T$ the centroid of $T$, $f$ continuous, and $\sigma_F > 0$ large enough for
$a^{\mathrm S}_h$ to be coercive on $\VDG$. The load is the centroid rule applied to
$\int_\Omega f v_h$; the exact load is discussed in Remark~\ref{rem_sipg_limits}.
Recall from Section~\ref{sec_spaces} that $\VDG = \CRm \oplus \Zsp$, with $\Zsp$ spanned
by the functions $z_F$, $F \in \Fi$, and $\CRm$ spanned by the $\varphi_G$, $G \in \Fh$.
Including the boundary basis functions in the complementary space gives
\[
  Z_b := \Zsp \oplus \operatorname{span}\{\varphi_F:F\in\Fb\},
  \qquad \VDG = \CRz \oplus Z_b.
\]
The following orthogonality is due to \cite{AyusoZikatanov2009}.

\begin{lemma}[$a^{\mathrm S}_h$-orthogonality of $\CRz$ and $Z_b$]
\label{lem_sipg_orth}
$a^{\mathrm S}_h(v,z)=a^{\mathrm S}_h(z,v)=0$
for all $v\in\CRz$ and $z\in Z_b$.
\end{lemma}

\begin{proof}
See \cite{AyusoZikatanov2009}.
\end{proof}

Write the SIPG-0 solution as $u_h=u_h^{\mathrm{CR}}+z_h$, where
$u_h^{\mathrm{CR}}=\Pi u_h\in\CRz$ and $z_h\in Z_b$. Lemma~\ref{lem_sipg_orth} splits the
discrete problem into two independent ones:
\begin{equation}
  a^{\mathrm S}_h(u^{\mathrm{CR}}_h, v) = \ell_h(v) \quad \forall v \in \CRz, \qquad
  a^{\mathrm S}_h(z_h, z) = \ell_h(z) \quad \forall z \in Z_b .
  \label{eq_sipg_split}
\end{equation}
For $u, v \in \CRz$ all jumps have zero mean on every face, so
$a^{\mathrm S}_h(u, v) = \sum_T \int_T \kappa \nabla u \cdot \nabla v$; since
$\varphi_G(x_T) = \tfrac13$ on each cell $T \supset G$, the first problem
in~\eqref{eq_sipg_split} is the Crouzeix--Raviart method with load
$\ell_h(\varphi_G) = \sum_{T \supset G} \tfrac{|T|}{3}\, f(x_T)$. Since
$\avg{z}(m_F)=0$ for $z\in Z_b$ and $F\in\Fi$, and $\Pi u_h=u_h^{\mathrm{CR}}$,
\begin{equation}
  \avg{u_h}(m_F) = u^{\mathrm{CR}}_h(m_F) \quad(F\in\Fi), \qquad
  \frac{1}{|T|}\int_T \Pi u_h
  = \frac13 \sum_{F \subset \partial T} u^{\mathrm{CR}}_h(m_F) ,
  \label{eq_sipg_averages}
\end{equation}
the last identity by $\int_T \varphi_F = |T|/3$. Hence the interior midpoint averages
of $u_h$ and the cell averages of $\Pi u_h$ are those of the Crouzeix--Raviart solution,
for every coercive choice of the penalties, and inherit its discrete maximum principle.

\begin{theorem}[Positivity of interior midpoint averages and CR-projected cell averages]
\label{thm_sipg_dmp}
Let every cell of $\Th$ be non-obtuse and $f \ge 0$. Then the SIPG-0 solution satisfies
\[
  \avg{u_h}(m_F) \ge 0 \quad \forall F \in \Fi, \qquad
  \int_T \Pi u_h \ge 0 \quad \forall T \in \Th .
\]
If $f \le 0$, both inequalities are reversed.
\end{theorem}

\begin{proof}
By~\eqref{eq_sipg_averages} it suffices to show $u^{\mathrm{CR}}_h(m_G) \ge 0$ for all
interior $G$. The Crouzeix--Raviart matrix $\kappa\Smat$, $\Smat = \sum_T \Smat_T$
with $\Smat_T$ from~\eqref{eq_S_T}, has off-diagonal entries
$(\Smat_T)_{FG} = -2\cot\phi^T_E$, $E$ the third face of $T$, which are nonpositive
on a non-obtuse mesh \cite{OhmoriUshijima1984,BarrenecheaJohnKnobloch2025}. The
reduced matrix (interior faces) is symmetric positive definite, hence a Stieltjes
matrix, and $(\kappa\Smat)^{-1} \ge 0$ entrywise \cite{Varga}. The load vector has
entries $\sum_{T \supset G} \tfrac{|T|}{3} f(x_T) \ge 0$, so $u^{\mathrm{CR}}_h(m_G) \ge 0$.
The cell averages of $\Pi u_h$ follow from~\eqref{eq_sipg_averages}.
\end{proof}

\begin{remark}
\label{rem_sipg_limits}
(i) With the exact load $\int_\Omega f v_h$ the same proof gives the result under the
hypothesis $\int_\Omega f\varphi_G \ge 0$ for all interior $G$, which does not follow
from $f \ge 0$ since $\varphi_G$ changes sign on its cells; the centroid rule is a
nonnegative-weight load in the sense of~\eqref{eq_load} with $f$ frozen at the cell
centroids, and it keeps the cell balance $\sum_{F \subset \partial T} \ell_{T,F} = |T| f(x_T)$.
(ii) The bounds control interior midpoint averages and the cell averages of $\Pi u_h$:
vertex values of a
Crouzeix--Raviart function are not convex combinations of its midpoint values
($u_T(a_1) = u(m_{12}) + u(m_{13}) - u(m_{23})$), and $\Pi u_h$ is guaranteed to be nonnegative on the
medial triangle of each cell.
(iii) The decoupling~\eqref{eq_sipg_split} needs the symmetric form and $\mu = 0$:
for IIPG-0 and NIPG-0, $a_h(z_F, \varphi_G) \ne 0$ pollutes the Crouzeix--Raviart
rows, and for $\mu > 0$ the mass tested against the full DG space couples the parts
through $\int_\Omega \varphi_F z_F = \tfrac13(|T^+| - |T^-|)$. Testing the mass and load
against $\Pi v_h$ as in Section~\ref{sec_dg} makes the complementary equations homogeneous,
so the complementary component vanishes, since $\Pi z=0$ for $z\in Z_b$
by~\eqref{eq_Pi}. The mass on the Crouzeix--Raviart part is unchanged, since $\Pi$
is the identity there; this is why the exact mass matrix
of Proposition~\ref{prop_mass} is available. For $\mu > 0$ the role of this appendix is
then played by Theorem~\ref{thm_bounds} on a non-obtuse mesh, where no face is shifted.
(iv) The argument is dimension-independent: in $d=3$ dimensions the midpoints become face
centroids, $\varphi_F = 1 - d\lambda$ with $\varphi_F(x_T) = 1/(d+1)$, the off-diagonal
entries of the Crouzeix--Raviart stiffness are
$(\Smat_T)_{FG} = -\tfrac{|F||G|}{|T|}\cos\theta_{FG}$ with $\theta_{FG}$ the dihedral
angle between $F$ and $G$, and ``non-obtuse'' means that all dihedral angles of every
tetrahedron are at most $\pi/2$.
\end{remark}

\section{A hybridized interior penalty form of the PGCR method}
\label{app_hybrid}

The PGCR method can be interpreted as the statically condensed form of a hybridizable
interior penalty method: the trace unknowns are the node values $U_F$, the local
solves are trivial, and the condensed system is~\eqref{eq_system}. This gives a third
description of the method, next to the DG form~\eqref{eq_ip0_CR_Z_1} and the
Petrov--Galerkin form~\eqref{eq_PCR_1}, and explains why the penalty parameters do not
appear in~\eqref{eq_system}. We make this precise below.

Hybridizable interior penalty methods \cite{OikawaKikuchi2010,LehrenfeldSchoberl2016,FabienKnepleyRiviere2019} add a trace
unknown $\hat u$ on the faces and penalize the hybrid jump $u_h - \hat u$ on each cell
boundary instead of $\jump{u_h}$. We take piecewise constant traces
$\hat u \in \mathbb R^{\Fh}$, $\hat u_F = \Pi_F^0 g$ for $F \in \Fb$, evaluate the trial jump
at $q_F$, test against face means, and put mass and load on the trace equations: for
$(v_h, \hat v) \in \VDG \times \mathbb R^{\Fi}$, with $\hat v_F = 0$ on boundary faces,
\begin{align}
a^{\rm hyb}_h\bigl((u_h,\hat u),(v_h,\hat v)\bigr)
 &:= \sum_T \Bigl[ \int_T \kappa\, \nabla u_T \cdot \nabla v_T
   + \sum_{F \subset \partial T} |F| \bigl( \sigma_F (u_T(q_F) - \hat u_F)
     - \kappa\, \nabla u_T \cdot n^T_F \bigr) \bigl( \Pi^0_F v_T - \hat v_F \bigr) \Bigr]
   \notag \\
 &\qquad + \mu \sum_T \sum_{F \subset \partial T,\, F \in \Fi}
     \Bigl( \int_T u_T\, \varphi_F \Bigr)\, \hat v_F
   \;=\; \sum_{F \in \Fi} b_F\, \hat v_F =: \ell^{\rm hyb}_h(\hat v) .
   \label{eq_hyb}
\end{align}
This is the incomplete ($\epsilon = 0$) member of the family of
\cite{FabienKnepleyRiviere2019} with face integrals replaced by face means and $P_0$
traces; they use traces of degree $k \ge 1$.

\begin{proposition}[Static condensation]
\label{prop_hybrid}
Let $\sigma_F > 0$. Then $(u_h, \hat u)$ solves~\eqref{eq_hyb} if and only if
$u_T(q_F) = \hat u_F$ for every $T$ and $F \subset \partial T$, and
$(\A + \mu\mfMt)\, \hat u = b$ as in~\eqref{eq_system}. Thus $u_h \in \CRq$, the traces
are its node values, and the condensed system is~\eqref{eq_system}, independent of
$\sigma_F$.
\end{proposition}

\begin{proof}
Testing with $(\varphi_G|_T, 0)$: by $\nabla\varphi_G|_T = \tfrac{|G|}{|T|} n^T_G$ and
$\Pi^0_F \varphi_G|_T = \delta_{FG}$~\eqref{eq_CRbasis}, the volume and consistency
terms are $\pm \kappa |G|\, \nabla u_T \cdot n^T_G$ and cancel, leaving
$\sigma_G |G| (u_T(q_G) - \hat u_G) = 0$. Since $\{\varphi_G|_T\}_G$ spans $P_1(T)$,
these are all cell equations, and by~\eqref{eq_psi} $u_T = \sum_G \hat u_G \psi^T_G$.
Testing with $(0, e_F)$, $F \in \Fi$:
$\sum_{T \supset F} \bigl[ \kappa |F|\, \nabla u_T \cdot n^T_F
 - \sigma_F |F| (u_T(q_F) - \hat u_F) + \mu \int_T u_T \varphi_F \bigr] = b_F$;
by the cell equations the penalty vanishes, and inserting
$u_T = \sum_G \hat u_G \psi^T_G$ makes the mass term
$\mu \sum_{T \supset F} \sum_G (\mfMt_T)_{FG} \hat u_G = \mu\,(\mfMt \hat u)_F$ by
Proposition~\ref{prop_mass}, while
\eqref{eq_A_T} turns the flux sum into $\sum_{T \supset F} \sum_G (\A_T)_{FG} \hat u_G$:
row $F$ of~\eqref{eq_system}. The converse is the same computation read backwards.
\end{proof}

\begin{remark}
\label{rem_hybrid}
(i) Eliminating the cells from~\eqref{eq_hyb} gives the PGCR system
(Proposition~\ref{prop_hybrid}); eliminating the traces gives the DG form. For the
latter, choose $\hat v_F = \avg{v_h}(m_F)$ on interior faces: then
$\Pi^0_F v_T - \hat v_F = \pm \tfrac12 \jump{v_h}(m_F)$, the two cell contributions to a
face sum to the consistency, penalty (with coefficient $\sigma_F/2$ on interior faces
and $\sigma_F$ on boundary faces), mass
and load terms of~\eqref{eq_ip0_CR_Z_1}--\eqref{eq_ip0_CR_Z_RHS}, and $\hat u_F$
cancels. Proposition~\ref{prop_dg_pgcr} is the composition of the two eliminations,
and the midpoint averages $\avg{v_h}(m_F)$ in the mass and load
of~\eqref{eq_ip0_CR_Z_1} are the trace test functions induced by $v_h$. This is the
mechanism of \cite[\S3.7]{FabienKnepleyRiviere2019}, where eliminating the trace,
$\hat u_h = \avg{u_h} - \tfrac{1}{2\alpha} \jump{K \nabla u_h \cdot n}$, recovers
classical IIPG for $\epsilon = 0$ but not SIPG or NIPG for $\epsilon = \pm 1$. Here the
flux-jump correction is absent, $\hat u_F = \avg{u_h(q_F)}$, because the cell equations
annihilate the hybrid jump; accordingly the hybrid numerical flux
$-\kappa \nabla u_T \cdot n^T_F + \sigma_F (u_T(q_F) - \hat u_F)$ of
\cite[\S3.2]{FabienKnepleyRiviere2019} is the one-sided flux
$-\kappa \nabla u_T \cdot n^T_F$, free of any penalty contribution.

(ii) The penalty disappears because it multiplies a quantity the cell equations set to
zero; the local solve of static condensation is the identity. This needs the trial
jump at $q_F$ (face means would give $\CRm$), the face mean on the test side (the full
face integral lets the tangential variation of $u_T$ along the other faces enter the
cell equations, and the condensed matrix then depends on $\sigma_F$), and mass and load
on the trace equations (a cell load gives $u_T(q_G) - \hat u_G = O(h/\sigma_G)$).
Reduced-stabilization hybrid methods with $P_0$ traces are studied in \cite{Oikawa2015}.
\end{remark}

\section{}
\begin{lemma}[Node values $q_F$ are degrees of freedom for CR$(q)$]
\label{lem_nodes_dof}
Suppose that every cell-face margin $\varrho_F^T$ is nonnegative
and that on every cell at most one face has zero margin. Then on every cell $T$ the three
nodes are not collinear; with the faces labelled counterclockwise as in
Section~\ref{sec_monotone}, $|Q_T| > 0$; and consequently a function in $\CRq$ is
determined by its node values: the map $v \mapsto (v(q_F))_{F \in \Fh}$ is an
isomorphism of $\CRq$ onto $\mathbb R^{\Fh}$. Under (A) with the minimal offsets of
Definition~\ref{def_minimal} the hypothesis holds.
\end{lemma}

\begin{proof}
Let $c_T$ be the circumcenter of $T$ and $d_i = -n_i$ the inward normal of $F_i$. By
\eqref{eq_margin}, $q_{F_i} = c_T - r_i d_i$ with $r_i = \varrho^T_{F_i} |F_i| \ge 0$.
Writing $\det(x,y)$ for the $2\times 2$ determinant, the signed area is
\[
  |Q_T| = \tfrac12 \det\bigl(q_{F_2} - q_{F_1},\, q_{F_3} - q_{F_1}\bigr)
        = \tfrac12 \bigl( r_1 r_2 \det(d_1, d_2) + r_2 r_3 \det(d_2, d_3)
                          + r_3 r_1 \det(d_3, d_1) \bigr).
\]
Since $a_1, a_2, a_3$ are counterclockwise, so are the outward normals $n_1, n_2, n_3$,
hence also $d_1, d_2, d_3$, and consecutive ones are separated by the exterior angle
$\pi - \phi_k \in (0, \pi)$; thus all three determinants are positive. At most one $r_i$
vanishes, so at least one product $r_i r_j$ is positive and $|Q_T| > 0$. A linear
function on $T$ is then determined by its values at the three nodes, which gives the
isomorphism. For the last claim, Lemma~\ref{lem_offsets}(i) gives positive margins on
shifted faces; on an unshifted face the margin is $\tfrac12 \cot\phi^T_F$, zero only at
a right angle, and a triangle has at most one.
\end{proof}